\documentclass[12pt]{amsart}
\usepackage{amsthm}
\usepackage{amsmath}
\usepackage{amssymb}
\usepackage{comment}
\usepackage{enumitem}
\usepackage{amsfonts}
\usepackage{mathtools}
\usepackage{setspace}
\usepackage[dvipsnames]{xcolor}
\usepackage[hidelinks]{hyperref}
\usepackage{dynkin-diagrams}
\hypersetup{
    colorlinks=true,
    linkcolor=blue,
    urlcolor=red,
    citecolor=Green
    }
\usepackage{subfigure}\usepackage[utf8]{inputenc}

\advance\paperheight1.00cm
\advance\textheight1.00cm
\advance\vsize1.00cm
\advance\topskip-0.5cm
\advance\voffset-0.5cm

\usepackage{tikz,tikz-cd}
\usepackage{todonotes}
\usetikzlibrary{calc,decorations.markings,arrows.meta}
\DeclareTextFontCommand{\emph}{\color{blue}\em}

\newcommand{\precdot}{\mathrel{\ooalign{$\prec$\cr
\hidewidth\raise0.001ex\hbox{$\cdot\mkern0.6mu$}\cr}}}

\newtheorem{theorem}{Theorem}[section]
\newtheorem{proposition}[theorem]{Proposition}

\newtheorem{lemma}[theorem]{Lemma}
\newtheorem{corollary}[theorem]{Corollary}

\theoremstyle{definition}
\newtheorem{example}[theorem]{Example}
\newtheorem{definition}[theorem]{Definition}

\theoremstyle{remark}

\title{Chow rings and Hodge theory of Bruhat intervals}
\author{Yibo Gao}
\address{Beijing International Center for Mathematical Research, Peking University, Beijing 100871, China}
\email{gaoyibo@bicmr.pku.edu.cn}
\author{Tao Gui}
\address{Institute for Theoretical Sciences, Westlake University, No.\ 600 Dunyu Road, Xihu District, Hangzhou, Zhejiang Province 310030, China}
\email{guitao18@mails.ucas.ac.cn}
\author{Shixuan Zeng}
\address{School of the Gifted Young, University of Science and Technology of China, No. 96 Jinzhai Road, Baohe District, Hefei, Anhui Province 230026, China}
\email{zsx0515@mail.ustc.edu.cn}

\author{Shanwei Zhang}
\address{Qiuzhen College, Tsinghua University, Beijing 100084, China}
\email{zsw26@mails.tsinghua.edu.cn}


\begin{document}
\pagestyle{plain}
\begin{abstract}
We compute an explicit presentation for the equivariant cohomology of the Chow quotient of a closed Richardson variety by the principal one-parameter subgroup. The divisor generators are indexed by the elements of the corresponding open Bruhat interval. We then introduce the equivariant Chow ring of a Bruhat interval in an arbitrary Coxeter system and prove that it is Cohen--Macaulay by constructing a homogeneous basis indexed by paths in the Bruhat graph. The Hilbert series of its Artinian reduction, which we call the Chow ring of a Bruhat interval, is the Coxeter Chow polynomial introduced by Ferroni, Matherne and Vecchi. As a byproduct, we deduce the combinatorial invariance of the Coxeter Chow polynomials of Bruhat intervals, or equivalently, the combinatorial invariance of the Kazhdan--Lusztig polynomials. Furthermore, we prove that the Chow ring of a Bruhat interval in an arbitrary Coxeter system satisfies Poincar\'e duality, the hard Lefschetz theorem, and the Hodge--Riemann relations.
\end{abstract}
\maketitle

\section{Introduction}\label{sec:introduction}
In their 1979 seminal paper, Kazhdan and Lusztig introduced the remarkable polynomials \(P_{u,v}(q)\) for each comparable pair of elements in the Bruhat order of a Coxeter system  \cite{KL79}. For a Weyl group, the coefficients of these polynomials give the dimensions of the local intersection cohomology groups of Schubert varieties \cite{KL80}. The Bruhat order of a Coxeter system is very complicated in general, while Lusztig (ca. 1983) and Dyer \cite{Dyer87} independently conjectured that the abstract poset structure of the Bruhat interval \([u,v]\) determines the Kazhdan--Lusztig polynomial \(P_{u,v}(q)\), known as the \emph{combinatorial invariance conjecture} (CIC). This conjecture is fascinating while mysterious because the two intervals being compared may belong to different Coxeter systems, but the usual recursive definition of the Kazhdan--Lusztig polynomials does not depend only on the poset structure. The conjecture has attracted much attention. See \cite{Brenti03} for a nice survey, \cite{Brenti24} for a more up-to-date description of
the state of the art and \cite{BCM06,Patimo21,WilliamsonEtAl22,BLP23,BG25,BGL26} for some known cases and recent results on this conjecture\footnote{A claimed proof of the conjecture was released by OpenAI in October 2026.}.

One way to approach and understand this conjecture is to look for a combinatorial cohomology theory of Bruhat intervals explaining the combinatorial invariance. Matroids provide a remarkable parallel for this idea. The Chow ring of a (loopless) matroid has a presentation whose generators are the divisor classes indexed by its nonempty proper flats and whose relations depend on the poset of flats \cite{FY04}. For a realizable matroid over $\mathbb C$, it computes the cohomology ring of the De Concini--Procesi ``wonderful'' compactification of the projectivized hyperplane arrangement complement \cite{DCP95}. This compactification is also the Chow quotient of the arrangement Schubert variety by a suitable $\mathbb{C}^*$ action \cite{MMW26}. Furthermore, Adiprasito, Huh and Katz established the Hodge theory of Chow rings for arbitrary matroids \cite{AHK18}. By establishing a distinct combinatorial intersection cohomology theory and singular Hodge theory, Braden, Huh, Matherne, Proudfoot and Wang prove the nonnegativity of the coefficients of the Kazhdan--Lusztig polynomial of matroids \cite{BHMPlus}, introduced in \cite{EPW16}. For Coxeter systems, the combinatorial intersection cohomology theory is the theory of Soergel bimodules, developed in \cite{Soe90,Soe92,Soe07}. Elias and Williamson's (singular) Hodge theory of Soergel bimodules proves the nonnegativity of the coefficients of the classical Kazhdan--Lusztig polynomial for arbitrary Coxeter systems \cite{EW14}. 

In this paper, we develop the hidden combinatorial cohomology theory and combinatorial Hodge theory behind the shadow of the combinatorial invariance conjecture. We use all directed reflection paths in a Bruhat graph to construct a ring. Its degree-one generators are indexed by the elements in the open Bruhat interval $(u, v)$, and its Hilbert series recovers the Coxeter Chow polynomial of Ferroni, Matherne and Vecchi \cite{FMV}. The Coxeter Chow polynomials determine the Kazhdan--Lusztig polynomials via the theory of Kazhdan--Lusztig--Stanley polynomials \cite{Sta92} and Chow functions for posets \cite{FMV}.

We begin with the geometric setting that motivates our definitions. Let \(G\) be a complex semisimple group of adjoint type, let \(B\) and \(B^-\) be opposite Borel subgroups with common maximal torus \(T\), and let \(W\) be the Weyl group. For \(u<v\in W\) in the Bruhat order, we have the (closed) Richardson variety $X_u^v$ inside the complete flag variety $G/B$ defined by
\[
 X_u^v:=\overline{B^-uB/B}\cap\overline{BvB/B}.
\]

Define the regular dominant coweight by 
\[
\rho^\vee:=\sum_{s\in S}\omega_s^\vee, 
\]
where \(\omega_s^\vee\) are the fundamental coweights. We parametrize the corresponding principal one-parameter subgroup by \(\chi(t):=\rho^\vee(t^{-1})\), so a generic orbit runs from \(u\) to \(v\). Write
\[
Y_u^v:=X_u^v/\!/_{\rm Chow}\chi
\]
for the closure of the generic orbit cycles in the Chow variety of $X_u^v$, known as the \emph{Chow quotient} by the corresponding $\mathbb C^*$-action. See \cite{ORCW25} and Section~\ref{subsec:Chow quotient} for our cycle convention. Knutson's \emph{stable map quotient}
\[
\mathcal M_u^v:=X_u^v/\!/_{\rm StMap}\chi
\]
remembers the parametrized orbit and its degenerations \cite{Knutson}. For \( u<z<v\), let \(D_z\) be the boundary divisor on \(\mathcal M_u^v\), where the source curve has a node over the fixed flag \(zB/B\). In Section~\ref{sec:geometric}, we show that these divisor classes generate the cohomology $H^{*}(\mathcal M_u^v; \mathbb{R})$, which is isomorphic to $H^{*}( Y_u^v; \mathbb{R})$ (see Section~\ref{subsec:Chow quotient}).

To give their relations, let \(E:=X^*(T)\otimes_{\mathbb Z}\mathbb R\) be the weight space and let \(A:=\operatorname{Sym}_{\mathbb R}(E)\) be its symmetric algebra, with the algebraic convention that characters are of degree one. Our choice of coweight $\rho^\vee$ gives a functional \(\lambda(\alpha):=\langle\alpha,\rho^\vee\rangle\) on $E$. For the positive root $\alpha$, we define its normalization by
\begin{equation}\label{eq:path-normalization}
\overline{\alpha}:=\alpha/\lambda(\alpha).
\end{equation}
Recall that the \emph{directed Bruhat graph} has edges $x\rightarrow s_{\alpha}x$, with \emph{(left) label} $\alpha>0$ for $x<s_{\alpha}x$ in Bruhat order. Let \(\mathcal P_{u,v}\) consist of all directed paths in the Bruhat graph from \(u\) to \(v\). In particular, these paths may contain \emph{long edges} that are of the form $x\rightarrow s_{\alpha}x$ with $\ell(s_{\alpha}x)-\ell(x)>1$. For \(u<z<v\), set
\begin{equation}\label{eq:path-difference}
t_{\pi,z}:=\overline{\alpha}-\overline{\beta}
\end{equation}
if a path \(\pi\) passes through \(z\) with the incoming label \(\alpha\) and the outgoing label \(\beta\), and \(t_{\pi,z}:=0\) if $\pi$ does not pass through $z$. We define the following ideals
\begin{equation}\label{eq:path-ideal}
\widetilde{\mathcal J}_{u,v}:=\bigcap_{\pi\in\mathcal P_{u,v}}(x_z-t_{\pi,z}\mid u<z<v),\qquad\mathcal J_{u,v}:=\varepsilon(\widetilde{\mathcal J}_{u,v}),
\end{equation}
of the polynomial rings \(A[x_z\mid u<z<v]\) and \(\mathbb R[x_z\mid u<z<v]\), respectively, where \(\varepsilon\) is the natural surjection induced by the augmentation map \(A\to\mathbb R\). We write \(A_+:=\ker(A\to\mathbb R)\) for the augmentation ideal of \(A\). Thus the relations in the following ordinary cohomology are obtained by first intersecting the path ideals and then setting the characters equal to zero. The following is our main geometric result.

\begin{theorem}\label{thm:geometric}
The equivariant and ordinary cohomology of the principal Chow quotient of the closed Richardson variety \(X_u^v\) have the presentations
\[
\begin{aligned}
    H_T^{2\bullet}(Y_u^v;\mathbb R)&\simeq\dfrac{A[x_z\mid u<z<v]}{\widetilde{ \mathcal J}_{u,v}},\\
    H^{2\bullet}(Y_u^v;\mathbb R)&=\dfrac{H_T^{2\bullet}(Y_u^v;\mathbb R)}{A_+H_T^{2\bullet}(Y_u^v;\mathbb R)}\simeq\dfrac{\mathbb R[x_z\mid u<z<v]}{\mathcal J_{u,v}}.
\end{aligned}
\]
In particular, the odd cohomology of \(Y_u^v\) vanishes. Under the cohomological identification with the stable map quotient, \(x_z\) represents the Chern class \(c_1^T(\mathcal O(D_z))\) equivariantly and the divisor class \([D_z]\) ordinarily.
\end{theorem}

We will prove Theorem~\ref{thm:geometric} in Section~\ref{sec:geometric}. The key point is that $T$-fixed points on $\mathcal M_u^v$ are indexed by directed reflection paths in the Bruhat graph of $[u,v]$. See \cite[Section 5.2]{Knutson} for the full flag manifold case. By Lemma~\ref{lem:geo-fix}, the \(T\)-weight of the node-smoothing line over \(z\) is the difference between the normalized root labels of the incoming and outgoing branches. This gives the \(t_{\pi,z}\) and explains the root labels in \eqref{eq:path-ideal}. For instance, \(x_zx_w=0\) for incomparable $z$ and $w$, since a directed path can meet at most one of them.

The above formulas apply verbatim to an arbitrary Coxeter system \((W,S)\). We use the standard geometric realization (see \cite[Section~4.2]{BB05}) of \((W,S)\) over $\mathbb{R}$ with unit simple roots, then take \(E\) to be the span of the simple roots in the support of \(v\), and again let \(A:=\operatorname{Sym}_{\mathbb R}(E)\). Every left label of a cover relation in \([u,v]\) corresponds to a positive root in \(E\) by the subword criterion \cite[Chapter~2]{BB05}. Let \(\lambda\in E^*\) be a regular dominant element satisfying \(\lambda(\alpha_s)=1\) for every simple root in this support. Write \(\Phi^+\) for the positive roots of the parabolic subgroup generated by the support of $v$. By our choice of $\lambda$, each positive root has a positive evaluation. It follows that the formulas \eqref{eq:path-normalization}, \eqref{eq:path-difference}, and \eqref{eq:path-ideal} also apply in this standard geometric realization. For a Coxeter system where the corresponding varieties need not exist, the above formulas motivate the following definition, which provides a combinatorial cohomology theory of Bruhat intervals without spaces.

\begin{definition}\label{def:bruhat-chow}
For any Bruhat interval $[u,v]$ in an arbitrary Coxeter system \((W,S)\), we define the \emph{equivariant Chow ring} \(\widetilde{\mathrm{CH}}_{u,v}\) and the \emph{Chow ring} \({\mathrm{CH}}_{u,v}\) to be, respectively,
\begin{equation}\label{eq:Chow}
\widetilde{\mathrm{CH}}_{u,v}:=\dfrac{A[x_z\mid u<z<v]}{\widetilde{ \mathcal J}_{u,v}}, \qquad \mathrm{CH}_{u,v}:=\dfrac{\mathbb R[x_z\mid u<z<v]}{\mathcal J_{u,v}}.
\end{equation}
For a singleton interval $[u,u]$, we take \(\widetilde{\mathrm{CH}}_{u,u}:=A\) and \(\mathrm{CH}_{u,u}:=\mathbb R\).
\end{definition}

Although the generators \(x_z\) are naturally indexed by the elements of the open Bruhat interval, the coefficients in their relations may depend on the realization. For example, \([\mathrm{id},st]\) is a four-element diamond both in type \(A_1\times A_1\) and in type \(A_2\). In the ordinary Chow rings, the generators satisfy the linear relations \(x_s=x_t\) in type \(A_1\times A_1\) and \(2x_s=x_t\) in type \(A_2\). To see this, write $\alpha$ and $\beta$ for the simple roots. The path through \(s\) has the outgoing label \(\beta\) in the first case and \(\alpha+\beta\) in the second, and \(\overline{\alpha+\beta}=(\overline{\alpha}+\overline{\beta})/2\). Nevertheless, we have the following invariance assertion for the Hilbert series.

\begin{theorem}\label{thm:free}
For $u<v$ in an arbitrary Coxeter system \((W,S)\), the equivariant Chow ring \(\widetilde{\mathrm{CH}}_{u,v}\) is finite free over \(A\) of rank \(\lvert\mathcal P_{u,v}\rvert\). In particular, it is Cohen--Macaulay of Krull dimension \(\dim E\). Consequently, every Artinian reduction by a linear system of parameters has the same Hilbert series as \(\mathrm{CH}_{u,v}\). \end{theorem}

Ferroni, Matherne and Vecchi introduced the Chow function with respect to a $P$-kernel for a graded poset $P$ \cite[Definitions~3.2 and~3.3]{FMV}. It is well-known that the Kazhdan--Lusztig \(R\)-polynomials of a Coxeter system form a kernel for a Bruhat interval. Define the \emph{reduced \(R\)-polynomial} via
\[
\widehat R_{x,x}:=-1, \quad \text{ and } \quad \widehat R_{x,y}:=R_{x,y}(q)/(q-1) \text{ for } x<y.
\]
Then the \emph{Coxeter Chow
polynomial} \(H_{u,v}(q)\) is defined to be the \((u,v)\)-entry of
\[
-\widehat R^{-1},
\] 
where $\widehat R$ is regarded as an element of the incidence algebra and its inverse is taken with respect to the incidence convolution. Our first main algebraic result shows that the path formula of \cite[Theorems~1.9 and~6.5]{FMV}, based on Dyer's reflection orders \cite{Dyer93}, has the following algebraic interpretation.

\begin{theorem}\label{thm:hilbert}
For an arbitrary Coxeter system \((W,S)\), fix a reflection order \(\prec\) on the positive roots. Then for \(u<v\), we have
\[
\operatorname{Hilb}(\mathrm{CH}_{u,v},q)=\sum_{\pi\in\mathcal P_{u,v}}q^{k_\prec(\pi)}=H_{u,v}(q).
\]
Here \(k_\prec(\pi):=(\ell(v)-\ell(u)-\lvert\pi\rvert)/2 +\operatorname{des}_{\prec}(\pi)\), where \(\lvert\pi\rvert\) counts edges in the path $\pi$ and the descent statistic \(\operatorname{des}_{\prec}(\pi)\) counts consecutive pairs of edges with descending root labels under \(\prec\). In particular, \(\mathrm{CH}_{u,v}\) has top degree \(\ell(v)-\ell(u)-1\).
\end{theorem}

We call \(k_\prec(\pi)\) the \emph{path degree} of \(\pi\) with respect to \(\prec\). In the case of Weyl groups, Theorems~\ref{thm:geometric} and~\ref{thm:hilbert} imply that the coefficients of the Coxeter Chow polynomials compute the Betti numbers of the principal Chow quotients of Richardson varieties (after adjusting the unit-root realization to the character realization).

We will prove Theorems~\ref{thm:free} and~\ref{thm:hilbert} in Section~\ref{subsec:homogeneous-basis} and use them to deduce a proof of the combinatorial invariance conjecture in Section~\ref{sec:CIC!}. To do that, we introduce the notion of \emph{local reflection order}, which is a family of total orders on edges incident to $z$ for every element $z\in[u,v]$. In particular, a (global) reflection order gives a local reflection order (Lemma~\ref{lem:dihedral-count}). We then construct a filtration of our equivariant Chow ring using each local reflection order, which gives an upper bound for the value \(H_{u,v}(q)\) at each real $q$ with $0 < q < 1$, and \(H_{u,v}(q)\) attains the bound induced by a reflection order (Proposition \ref{prop:chow-minimum}). Since the set of local reflection orders depends only on the poset structures, this description implies the combinatorial invariance of the Coxeter Chow polynomials. Applying incidence inversion on every subinterval recovers the Kazhdan--Lusztig \(R\)-polynomials, and the Kazhdan--Lusztig recursion then recovers the Kazhdan--Lusztig polynomials.

\begin{corollary}[Combinatorial invariance] \label{cor:cic}
If \(\varphi:[u,v]\longrightarrow [u',v']\) is a poset isomorphism of Bruhat intervals in two (possibly different) Coxeter systems, then for every \([x,y]\subseteq [u,v]\),
\[
H_{x,y}=H_{\varphi(x),\varphi(y)},\qquad R_{x,y}=R_{\varphi(x),\varphi(y)},\qquad P_{x,y}=P_{\varphi(x),\varphi(y)} .
\]
\end{corollary}

\vspace{10pt}

Our Chow ring $\mathrm{CH}_{u,v}$ for Bruhat intervals fits naturally into the realm of several combinatorial Hodge theories. Over the past several decades, several settings have been discovered in which structures similar to the cohomology groups of classical Hodge theory arise, but where the underlying variety is missing. For example, McMullen established the Hodge theory for the polytope algebra of simple polytopes \cite{McMullen93}, and Karu established it for the intersection cohomology of arbitrary convex polytopes \cite{Karu04}. For Coxeter systems, Elias and Williamson established the Hodge theory of Soergel bimodules \cite{EW14}. For matroids, the corresponding theorems hold for both the Chow ring \cite{AHK18} and the intersection cohomology module \cite{BHMPlus}. See \cite{Huh22} and \cite{BP26} for nice surveys. 

For $u<v$ in a Coxeter system $(W,S)$, denote \(d:=\ell(v)-\ell(u)-1\). For $u\le z\le v$, let
\begin{equation}\label{eq:height}
h_z:=\lambda\!\left(\sum_{\gamma\in\Phi^+,\ z^{-1}\gamma<0}\gamma\right).
\end{equation}
Recall that $\lambda\in E^*$ satisfies $\lambda(\alpha_s)=1$ for every simple root $\alpha_s$ in the support of $v$. Note that on an upward edge \(z\to s_\alpha z\) in the Bruhat graph, one has
\[
h_{s_\alpha z}-h_z=\operatorname{ht}(z^{-1}\alpha)\lambda(\alpha)>0,
\]
where \(\operatorname{ht}\) is the sum of the simple-root coefficients. We define the open convex cone \(\mathcal K_{u,v}\subseteq \mathrm{CH}_{u,v}^1\) as consisting of the classes that admit an expression \(L=\sum_{u<z<v}a_z x_z\) with
\begin{equation}\label{eq:ample}
 \frac{a_z-a_x}{h_z-h_x}>\frac{a_y-a_z}{h_y-h_z}\qquad\text{for every }u\leq x<z<y\leq v,
\end{equation}
with the convention \(a_u=a_v:=0\). In particular, \(a_z>0\) for every \(u<z<v\). That is, the cone \(\mathcal K_{u,v}\) contains the classes whose representatives are strictly concave on every triple of comparable vertices, in the coordinate $h$. For example, taking \(a_z=(h_z-h_u)(h_v-h_z)\) satisfies these inequalities. We call the elements of \(\mathcal K_{u,v}\) \emph{ample classes} of $\mathrm{CH}_{u,v}$. We define the \emph{degree map} \(\deg:\mathrm{CH}_{u,v}^d\longrightarrow\mathbb R\) by the formula
\begin{equation}\label{eq:degree}
 \deg(x_{z_1}\cdots x_{z_{d}}):=\prod_{i=1}^{\ell(v)-\ell(u)}\lambda(\alpha_i)^{-1},\quad \text{ for } \quad u=z_0\lessdot z_1\lessdot\cdots\lessdot z_{\ell(v)-\ell(u)}=v ,
\end{equation}
where \(\alpha_i\) is the positive root labeling the \(i\)-th Bruhat cover relation. Proposition~\ref{prop:hodge-degree} shows that this formula determines the map \(\deg\) uniquely. 

For Bruhat intervals in Weyl groups, the principal Chow quotients of the corresponding Richardson varieties are rationally smooth \cite[Section 3]{Knutson}. Their real cohomology rings therefore satisfy the \emph{K\"ahler package}, including Poincar\'e duality, the hard Lefschetz theorem, and the Hodge--Riemann bilinear relations. For Bruhat intervals in general Coxeter systems, we show that our Chow rings still satisfy these properties in Hodge theory even when no corresponding varieties are available.

\begin{theorem}\label{thm:hodge}
Let \(u<v\) in any Coxeter system. Write \(\mathrm{CH}^j:=\mathrm{CH}_{u,v}^j\) and let $L$ be an element of \(\mathcal K_{u,v}\). Then \(\mathrm{CH}^j=0\) for \(j>d\) and the following statements hold.
\begin{enumerate}[label=\textup{(\roman*)},leftmargin=*]
\item \textup{(Poincar\'e duality theorem)} For every nonnegative \(j\leq\lfloor d/2\rfloor\), the bilinear pairing 
\[
\mathrm{CH}^j\times \mathrm{CH}^{d-j}\longrightarrow\mathbb R, \qquad (a,b)\longmapsto \deg\!\left(ab\right)
\]
\(\)
is non-degenerate;
\item \textup{(Hard Lefschetz theorem)} For every nonnegative \(j\leq\lfloor d/2\rfloor\), the multiplication map
\[
\mathrm{CH}^j\longrightarrow\mathrm{CH}^{d-j}, \qquad a\longmapsto L^{d-2j} a
\]
is an isomorphism;
\item \textup{(Hodge--Riemann relations)} For every nonnegative \(j\leq\lfloor d/2\rfloor\), the bilinear form
\[
 (a,b)\longmapsto (-1)^j\deg\!\left(L^{d-2j}ab\right)
\]
is positive definite on the kernel of multiplication by $L^{d-2j+1}$.
\end{enumerate}
\end{theorem}

Together with Theorem~\ref{thm:hilbert}, Poincar\'e duality explains the palindromic property of the Coxeter Chow polynomials, observed in \cite[Proposition 3.4]{FMV}. The hard Lefschetz theorem explains the unimodality of Coxeter Chow polynomials, implied by \cite[Theorem 3.12]{FMV} via the positivity theorem of Elias and Williamson \cite{EW14}. Along the proof of Theorem~\ref{thm:hodge}, we also show a curious fact that, when $d$ is even, the signature of the bilinear pairing in the middle degree is given by the evaluation $H_{u,v}(-1)$ of the Coxeter Chow polynomial (Proposition~\ref{prop:hodge-pairing}). We expect that one may combine our theory with the strategy in \cite{BHMPlus} and the results in \cite{AHL26} to give a new proof of the nonnegativity of the coefficients of Kazhdan--Lusztig polynomials for arbitrary Coxeter systems, modeled on Knutson's stable map resolutions of the Richardson varieties in the geometric setting \cite[Section 2.6]{Knutson}. We also believe that the above theorem will be useful with some other applications in the future study on the Bruhat order.

\subsection*{Acknowledgment} The idea of approaching and understanding the CIC as a shadow of a hidden combinatorial cohomology theory dates back to 2023. The second author would like to thank Nick Proudfoot and Allen Knutson for early communications, which make him be sure that the stable map quotient should be the correct model in the geometric setting. He also wants to thank Jacob Matherne for his inspiring talk on the Chow functions for posets in the 2024 Suzhou workshop on matroid theory, thank Botong Wang for his inspiring talk in the 2025 IAS workshop on combinatorics of enumerative geometry and valuable conversations on Chow quotients, and thank June Huh and Geordie Williamson, respectively, for the influence of their work on him. The first author would like to thank Tom Goertzen for his inspiring talk at Peking University in December 2025, which showcased the idea that Kazhdan--Lusztig polynomials are certain minimizers. Some of this work was conducted in May 2025 when the first two authors visited the Sydney Mathematical Research Institute for the program “Modern Perspectives in Representation Theory”. We thank the organizers Charlotte Chan, Thomas Lam, and Geordie Williamson for this wonderful workshop and thank Grant Barkley and Christian Gaetz for useful discussions. We also thank Francesco Brenti for useful comments. The first two authors are partially supported by NSFC Grant no. 12471309.

\subsection*{Declaration of AI usage} 
AI tools helped the authors understand the geometry of the Chow quotients and the stable map quotients, especially through the key example \ref{ex:key geometric}. ChatGPT provided technical details for several statements in Section~\ref{sec:Chow rings}. The authors also used it to explore the inductive strategy for proving the hard Lefschetz theorem and the Hodge–Riemann relations. The paper is written by the authors with limited AI-assisted language editing.

\section{Preliminaries}\label{sub:prelim}
\subsection{Chow quotients and stable map quotients of Richardson varieties}\label{subsec:Chow quotient}
Throughout this subsection, \(G\) is semisimple of adjoint type over \(\mathbb C\). We identify a Weyl group element with its flag in the complete flag variety \(G/B\). Write 
\[
C^v:=BvB/B, \quad C_u:=B^-uB/B, \quad \text{ and } \quad U_u^v:=C_u\cap C^v
\]
for the Schubert cell, the opposite Schubert cell, and the open Richardson variety, respectively. For \(u\leq v\) in the Bruhat order, the open Richardson variety \(U_u^v\) is smooth and irreducible of dimension \(\ell(v)-\ell(u)\), and its closure is the closed Richardson variety \(X_u^v\) \cite{Richardson92,Speyer23}. Let \(\mathbb C^*\) act on \(X_u^v\) through \(\chi:=-\rho^\vee\), in additive notation for cocharacters. Note that a point $x\in X_u^v$ belongs to \(U_u^v\) precisely when its limits at \(0\) and \(\infty\) are \(u\) and \(v\), respectively. For the rest of this subsection, we fix a pair \(u<v\), and write \(r:=\ell(v)-\ell(u)\).

For \(x\in U_u^v\), let \(f_x:\mathbb P^1\to X_u^v\) extend \(t\mapsto\chi(t)x\). The \emph{Chow quotient} \(Y_u^v\) is the closure in the Chow variety \(\mathrm{Chow}(X_u^v)\) of the cycles
\([\overline{\mathbb C^*\cdot x}]\) for general \(x\in U_u^v\). In the stable map construction, one keeps the parametrization. Let \(\beta:=(f_x)_*[\mathbb P^1]\) be the common class for general \(x\). The closure of the maps \([f_x]\) in the stack of genus-zero stable maps of class \(\beta\) is the \emph{stable map quotient} \(\mathcal M_u^v\). It is the component of the \(\mathbb C^*\)-fixed locus in \(\overline{\mathcal M}_{0,0}(G/B,\beta)\) containing these maps \cite[Sections~2.3 and~2.4, Theorem~2]{Knutson}. In particular, \(\mathcal M_u^v\) is a smooth proper Deligne--Mumford stack of dimension \(r-1\) with projective coarse moduli space \(M_u^v\) \cite[Theorems~1 and~2]{FultonPandharipande97}.

Recall that the maximal torus \(T:=B\cap B^-\) acts on $G/B$ preserving \(U_u^v\). For \(t\in T\) and \(x\in U_u^v\), we have
\[
 t_*[\overline{\mathbb C^*\cdot x}]=[\overline{\mathbb C^*\cdot(tx)}],\quad \text{ and } \quad t\circ f_x=f_{tx}.
\]
Thus \(T\) preserves both closures, acting on \(Y_u^v\) by pushforward of cycles and on \(\mathcal M_u^v\) by composition on the target \cite[Section~2.2]{Knutson}. 

Note that the coarse moduli space \(M_u^v\) and the Chow quotient \(Y_u^v\) are \(T\)-equivariantly homeomorphic, as shown in \cite[Section~3]{Knutson}. Indeed, if \(g\) is the order of the generic stabilizer on \(U_u^v\), let \((Y_u^v)^{(g)}\) be the closure of the cycles \((f_x)_*[\mathbb P^1]\) for generic \(x\). The cycle map \(M_u^v\to (Y_u^v)^{(g)}\) is proper and a bijection on geometric points \cite[Section 3]{Knutson}. Multiplying cycles by \(g\), we get another proper bijection \(Y_u^v\to (Y_u^v)^{(g)}\). Both bijections are \(T\)-equivariant homeomorphisms on complex points. In particular, \(Y_u^v\) is \emph{rationally smooth} \cite[Section 3]{Knutson}.

Also note that the map from the stack to its coarse space induces an isomorphism on real cohomology \cite{Behrend04}. The same holds for Borel equivariant cohomology by the spectral sequence over \(BT\) of the Borel fibration. Combining this isomorphism with the above observation, we may compute both rings in Theorem~\ref{thm:geometric} on \(\mathcal M_u^v\).

Every stable map in \(\mathcal M_u^v\) has a chain of noncontracted projective lines as its source, whose ordered nodes map to a strict chain of flags in \((u,v)\) \cite[Proposition~2, Corollary~1 and Lemma~1]{Knutson}. At the initial end of each component, the \(\mathbb C^*\)-weight of the source has the same positive value \(s\), measured on \(\mathbb C^*\) after dividing by the degree of any isogeny used to lift the action. In fact \(s=1\). Indeed, for an ample linearized line bundle \(L\) with fiber weights \(w_x\) at the fixed flags, the weight difference across a component is \(s\deg(f^*L|_{\mathrm{component}})\). Summing along the chain gives \(w_u-w_v=s\langle c_1(L),\beta\rangle\), whereas the parametrized orbit map gives \(w_u-w_v=\langle c_1(L),\beta\rangle\). 

Write \(\mathcal U_a^b\) for the smooth-source locus in \(\mathcal M_a^b\), where \(a<b\). We claim that there is an identification of \(\mathcal U_a^b\) with the quotient stack $[U_a^b/\mathbb C^*]$. Indeed, after choosing a coordinate that places the two distinguished ends at \(0\) and \(\infty\), we can write the map as \(f_x\), and rescaling this coordinate corresponds to the action of \(\mathbb C^*\) on \(x\). It is clear that these coordinates form a \(\mathbb G_m\)-torsor. Note that this description retains the finite stabilizers of multiply covered orbits.

For a chain \(Z=\{z_1<\cdots<z_k\}\) in the open interval \((u,v)\), set \(z_0:=u\), \(z_{k+1}:=v\), and let \(D_Z^\circ\) be the locus of stable maps whose node images are exactly $z_1, \ldots, z_k$. For \(u<z<v\), recall that \(D_z\) is the boundary divisor on \(\mathcal M_u^v\) where the source curve has a node over the fixed flag \(zB/B\). After normalization at the indicated nodes and gluing at the distinguished ends, we have
\begin{equation}\label{eq:geo-chain}
D_Z^\circ\simeq\prod_{i=0}^{k}\mathcal U_{z_i}^{z_{i+1}},\qquad D_Z:=\overline{D_Z^\circ}=\bigcap_{z\in Z}D_z \simeq\prod_{i=0}^{k}\mathcal M_{z_i}^{z_{i+1}}.
\end{equation}
We include the empty chain \(Z=\varnothing\), for which \(D_Z=\mathcal M_u^v\). Note that these are the boundary strata of Knutson \cite[Theorem~4 and Section~4.2]{Knutson}. The node-smoothing line is the tensor product of the two branch tangents. Note that the convexity of \(G/B\) \cite{FultonPandharipande97} allows the nodes to be smoothed independently, and the opposite \(\mathbb C^*\)-weights on the branches make each smoothing parameter \(\mathbb C^*\)-invariant. This argument applies to every full flag variety. Consequently the boundary \(\bigcup_{u<z<v}D_z\) is a simple normal crossings divisor and \(D_Z\) has codimension \(k\). Its irreducibility follows from the product description. By the above discussion, the \emph{dual complex} \cite{KX16} of the boundary then has one simplex for each nonempty chain in the open interval \((u,v)\) and it is the \emph{order complex} of  \((u,v)\). See \cite[Section 4.2]{Knutson}.

\subsection{Bruhat graphs and Dyer's formula} \label{subsec:Dyer}
Let \((W,S)\) be a Coxeter system. Recall that the (directed) \emph{Bruhat graph} of an interval \([u,v]\) has vertex set \([u,v]\) and edges
\[
    e:x\to s_\alpha x \qquad (\alpha\in\Phi^+,\ x<s_\alpha x)
\]
\cite[Definition~1.1]{DyerGraph91}. We call \(\alpha(e):=\alpha\) the left label of \(e\), which corresponds to the right label of the edge \(x^{-1}\to x^{-1}s_\alpha\) under inversion. For every edge \(e:x\to y\), the length difference \(\ell(y)-\ell(x)\) is a positive odd integer, and \(x\lessdot y\) if and only if this difference is one. In particular, paths in \(\mathcal P_{u,v}\) need not consist of cover relations. If a path consists entirely of cover relations, we call it a \emph{saturated path}. A more standard terminology here is that of a \emph{saturated chain}, and we use them interchangeably. Any rank $2$ Bruhat interval is a \emph{diamond}, and replacing one of its saturated paths by the other is called a \emph{diamond flip}. It is a well-known fact that any two saturated paths in $\mathcal P_{u,v}$ are connected by a sequence of diamond flips \cite[Proposition~4.3]{Dyer93}.

One of Dyer's key insights into the structure of Bruhat graphs is the reduction to rank two. Let \(V\subseteq E\) be a plane spanned by two linearly independent roots. Then
\[
D_V:=\langle s_\alpha\mid\alpha\in\Phi^+\cap V\rangle
\]
is a maximal dihedral reflection subgroup, equipped with its canonical simple reflections \cite[Section~2.8]{DyerRankTwo}. For each coset \(D_V x\), let \(x_0\) be its unique element of minimum length. The bijection
\[
D_V\longrightarrow D_V x,\qquad w\longmapsto wx_0,
\]
identifies the Bruhat graph of \(D_V\) with the induced Bruhat graph on \(D_V x\) \cite[Proposition~1.13]{Dyer87}, after applying inversion to account for our left labels. Write \(\ell_V\) for the length function on the coset induced by this identification, and denote the corresponding Bruhat intervals by \([a,b]_V\). Every directed path in \([a,b]_V\) is also a directed path in \([a,b]\).

For an edge \(e:x\to y\) with \(\alpha(e)\in V\), define
\begin{equation}\label{eq:SCS}
\delta_V(e):=\frac{\ell_V(y)-\ell_V(x)-1}{2},\qquad\delta(e):=\frac{\ell(y)-\ell(x)-1}{2}.
\end{equation}
Dyer's rank-two length formula \cite[(2.14)]{DyerRankTwo} states that
\begin{equation}\label{eq:defect}
\delta(e)=\sum_{V\ni\alpha(e)}\delta_V(e),
\end{equation}
where the sum ranges over all planes spanned by roots and containing \(\alpha(e)\). 

We will also use the following identities for roots in $V$. Suppose that the canonical simple generators for $D_V$ are $s$ and $t$, and for each reflection $r\in D_V$, write $\alpha_r$ for the corresponding positive root. Let $R=st$. Write $c_k$ for the coefficients in \cite[(3.3)]{DyerRankTwo}, where the two parameters are equal in our unit-root realization. By \cite[(3.16) and (3.23)]{DyerRankTwo}, the vectors
\[
\gamma_i:=c_{i+1}\alpha_s+c_i\alpha_t,\qquad i\in\mathbb Z,
\]
are roots satisfying $\mathbb R\gamma_i=\mathbb R\alpha_{R^is}$. By \cite[(3.26)]{DyerRankTwo}, we have
\begin{equation}\label{eq:dihedral-wedge}
\gamma_i\wedge\gamma_j=(c_{i+1}c_j-c_ic_{j+1})\alpha_s\wedge\alpha_t=c_{j-i}\alpha_s\wedge\alpha_t.
\end{equation}

\subsection{Kazhdan--Lusztig--Stanley polynomials and Chow polynomials for posets}\label{subsec:kls-chow}
We briefly recall the definitions in the Kazhdan--Lusztig--Stanley theory and the theory of Chow functions for posets. We follow the convention and terminology of \cite{Proudfoot18} and \cite{FMV}.

Let \(Q\) be a finite graded poset and let \(r_{x,y}\) be the rank of \([x,y]\) for \(x\leq y\) in \(Q\). The \emph{incidence algebra} $\mathcal{I}(Q)$ consists of families \(f=(f_{x,y})_{x\leq y}\) with entries in \(\mathbb Z[q]\). Its product and the multiplicative identity are given by
\[
 (fg)_{x,y}:=\sum_{x\leq z\leq y} f_{x,z}g_{z,y},\qquad \mathbf{1}_{x,y}:=\begin{cases}1,&\text{ if }x=y,\\0,&\text{ if }x<y.\end{cases}
\]

On the subalgebra consisting of those $f$ with \(\deg f_{x,y}\leq r_{x,y}\), we have an involution $\rm rev$ defined by
\[
f^{\rm rev}_{x,y}(q):=q^{r_{x,y}}f_{x,y}(q^{-1}).
\]

An element \(\kappa\) of this subalgebra is called a \emph{kernel} if \(\kappa_{x,x}=1\) and \(\kappa^{\rm rev}=\kappa^{-1}\). If \(\kappa\) is a kernel, then there are right and left \emph{Kazhdan--Lusztig--Stanley (KLS) functions} \(f\) and \(g\), uniquely determined by the conditions
\begin{itemize}
    \item $f_{x,x}=g_{x,x}=1$ for all $x \in Q$;
    \item $\deg f_{x,y}<r_{x,y}/2$, $\deg g_{x,y}<r_{x,y}/2$ for all $x<y$;
    \item $f^{\rm rev}=\kappa f$, $g^{\rm rev}=g\kappa$.
\end{itemize}
See \cite{Sta92} and \cite[Theorem~2.2]{Proudfoot18}.

If \(\kappa\) is a kernel, it is known that the polynomial \(\kappa_{x,y}(q)\) is divisible by \(q-1\) for \(x<y\) \cite[Lemma~3.1]{FMV}. Ferroni, Matherne and Vecchi \cite{FMV} define the \emph{reduced kernel} $\widehat\kappa$ by
\[
\widehat\kappa_{x,x}:=-1,\qquad\widehat\kappa_{x,y}:=\frac{\kappa_{x,y}(q)}{q-1}\quad(x<y),
\]
and the associated \emph{Chow function} \(H^\kappa\) by
\[
H^\kappa=-\widehat\kappa^{-1}.
\]
Thus by definition, \(H^\kappa\) has diagonal entries \(1\), and for \(x<y\) it satisfies
\[
H^\kappa_{x,y}=\sum_{x<z\leq y}\widehat\kappa_{x,z}H^\kappa_{z,y}.
\]

Now we focus on the settings of the Bruhat order in Coxeter systems. For a Bruhat interval \([u,v]\) in a Coxeter system \((W,S)\), we use the rank \(r_{x,y}=\ell(y)-\ell(x)\) for $u\le x\le y\le v$. Then the Kazhdan--Lusztig \(R\)-polynomials form a kernel \cite[Lemma~2.1]{KL79}. Its right KLS function gives the classical Kazhdan--Lusztig polynomials \(P_{x,y}(q)\), and its Chow function is called the \emph{Coxeter Chow function} \cite[Section~6]{FMV}. We work in the standard parabolic subgroup generated by the support of \(v\). By the subword criterion, the interval \([u,v]\) is contained in this subgroup, and the root labels of all edges in its Bruhat graph lie in the corresponding geometric representation \(E\) \cite[Chapters~2 and~4]{BB05}. Note that even when \(W\) is infinite, the interval \([u,v]\), its Bruhat graph, and the set of directed reflection paths \(\mathcal P_{u,v}\) are all finite.

Recall that a \emph{reflection order} \(\prec\) is a total order on \(\Phi^+\) satisfying
\[
\alpha\prec\beta\implies\alpha\prec a\alpha+b\beta\prec\beta
\]
whenever \(\alpha,\beta,a\alpha+b\beta\in\Phi^+\) and \(a,b>0\) \cite[Section~2]{Dyer93}. For an edge \(e:x\to s_\alpha x\), write \(\alpha(e):=\alpha\) for its positive root label. The reflection order induces a \emph{lexicographic order} on \(\mathcal P_{x,y}\) by comparing the root labels at the first position where two paths differ. 

For \(\pi=(e_1,\ldots,e_m)\in\mathcal P_{x,y}\), an interior vertex \(z\) of \(\pi\) is called a \emph{descent} if \(\alpha(e_{i+1})\prec\alpha(e_i)\), where \(e_i\) and \(e_{i+1}\) are the incoming and outgoing edges at \(z\), respectively. Define
\[
\operatorname{des}_\prec(\pi) :=\#\{z:z\text{ is a descent of }\pi\},
\]
and set
\begin{equation}\label{eq:path-degree}
k_\prec(\pi):=\frac{r_{x,y}-m}{2}+\operatorname{des}_{\prec}(\pi).
\end{equation}
Since every reflection changes length by an odd number, we have \(k_\prec(\pi)\in\mathbb Z_{\geq 0}\). Moreover, consecutive root labels are distinct, so
\[
k_\prec(\pi)+k_{\prec^{\mathrm{op}}}(\pi)=r_{x,y}-1\qquad (x<y),
\]
where \(\prec^{\mathrm{op}}\) denotes the reverse reflection order.

The path formula of Ferroni, Matherne and Vecchi is
\begin{equation}\label{eq:fmv-path-sum}
    H_{x,y}(q)=\sum_{\pi\in\mathcal P_{x,y}}q^{k_\prec(\pi)}\qquad(x<y).
\end{equation}
See \cite[Theorem~6.5]{FMV}, building on Dyer's increasing-path formula \cite[Corollary~3.4]{Dyer93}. Note that \cite{FMV} use the right labels, which correspond to our left labels under the inversion map \(w\mapsto w^{-1}\). For example, in \([\mathrm{id},sts]\) in type \(A_2\), order the reflections by \(s\prec sts\prec t\). The four paths of length $3$ have \(0,1,1,2\) descents, while the unique path of length \(1\) has degree \(1\) in \eqref{eq:path-degree}, giving \(H_{\mathrm{id},sts}(q)=1+3q+q^2\).

\section{Equivariant and ordinary cohomology of Chow quotients}\label{sec:geometric}
All Chow groups and cohomology groups in this section have real coefficients. 

\begin{lemma}\label{lem:geo-open}
For any finite collection of positive-rank intervals \([a_j,b_j]\), the product \(\prod_{j=1}^{k}\mathcal U_{a_j}^{b_j}\) in Section~\ref{subsec:Chow quotient} has Chow ring \(\mathbb R\), concentrated in codimension zero.
\end{lemma}

\begin{proof}
We first explain why the product of open Richardson varieties \(P=\prod_j U_{a_j}^{b_j}\) has trivial Chow groups in positive codimension. We use the flag-incidence construction of \cite[Proposition~3.21]{Speyer23}, stated there for type \(A\). For a general flag variety, we write \(w_0\) for the longest element, \(N:=\ell(w_0)\), and \(\operatorname{pos}\) for the relative position of two flags, with \(\operatorname{pos}(gB,hB)=w\) when \(g^{-1}h\in B\dot wB\). For a pair \(a<b\), consider
\[
 V=\{(x,F):x\in C^b,\ \operatorname{pos}(x,F)=a^{-1}w_0\}.
\]
Recall that the Schubert cell \(C^b\) admits a section of \(G\to G/B\) via root subgroups. Translating by this section, we can identify \(V\) with \(C^b\times C^{a^{-1}w_0}\), which is an affine space. The condition \(F\in C^{w_0}\) cuts out an open subset of \(V\). Note that the unipotent radical \(N^+\) of \(B\) acts simply transitively on \(C^{w_0}\), and the fiber at \(F_0:=w_0B\) is \(U_a^b\). Thus this open subset is isomorphic to \(N^+\times U_a^b\) by \((n,x)\mapsto(nx,nw_0B)\). Since \(N^+\simeq\mathbb A^N\), by the product of these constructions, we see that \(P\) times an affine space is an open subset of an affine space. By the homotopy invariance and the Chow localization sequence \cite[Sections~1.8 and~1.9]{Fulton98}, we have \(\operatorname{CH}^*(P)=\mathbb R\).

Now let \((\mathbb C^*)^k\) act on \(P\) factor by factor, and let \(t_j\) be the first Chern class of the standard character of its \(j\)th factor. Then the forgetful map induces
\[
\operatorname{CH}_{(\mathbb C^*)^k}^*(P)/(t_1,\ldots,t_k)\simeq \operatorname{CH}^*(P)
\]
by \cite[Corollary~2.3.1]{Brion97}. We claim that each \(t_j\) already vanishes in \(\operatorname{CH}_{(\mathbb C^*)^k}^1(P)\). To see this, take an ample \(T\)-linearized line bundle \(L\) on the flag variety of the \(j\)th factor. The Schubert cell \(C^{b_j}\) and the opposite Schubert cell \(C_{a_j}\) are \(\mathbb C^*\)-representations in root subgroup coordinates. Equivariant homotopy invariance therefore identifies the first Chern class of \(L\) on each cell with the character of its fiber at the corresponding fixed flag. Restricting both classes to \(U_{a_j}^{b_j}\) and pulling back to \(P\), we get \((w_{a_j}-w_{b_j})t_j=0\), where \(w_x\) is the fiber weight at the fixed flag $xB$ as in Section~\ref{subsec:Chow quotient}. Note that the difference \((w_{a_j}-w_{b_j})\) is nonzero, since it is the degree of \(L\) on the parametrized orbit joining \(a_j\) to \(b_j\). 

Therefore, \(\operatorname{CH}_{(\mathbb C^*)^k}^*(P)=\mathbb R\). Recall in Section~\ref{subsec:Chow quotient} that the quotient stack \([P/(\mathbb C^*)^k]\) is identified with the product \(\prod_{j=1}^{k}\mathcal U_{a_j}^{b_j}\), and its Chow ring is the equivariant Chow ring of \(P\) \cite{EdidinGraham98}. This proves the lemma.
\end{proof}

For a chain \(Z\) in \((u,v)\), by \eqref{eq:geo-chain}, the class of the stratum closure \(D_Z\) is the product of the divisors indexed by elements in \(Z\). The generation assertion in Theorem~\ref{thm:geometric} will follow by computing the Chow groups of the open strata \(D_Z^\circ\).

\begin{proposition}\label{prop:geo-boundary}
The group \(\operatorname{CH}^k(\mathcal M_u^v)\) is spanned by \(\prod_{z\in Z}[D_z]\), where \(Z\) ranges over the \(k\)-element chains in \((u,v)\).
\end{proposition}

\begin{proof}
Filter \(\mathcal M_u^v\) by the closed loci of maps with at least \(j\) nodes. The difference of successive loci is the disjoint union of the \(D_Z^\circ\) with \(|Z|=j\). By \eqref{eq:geo-chain} and Lemma~\ref{lem:geo-open}, the only nonzero Chow group of each such stratum is spanned by its fundamental class. This class lifts to the class of its closure. Applying localization for Chow groups of stacks to each step of this filtration \cite{Kresch99}, we see that the classes \([D_Z]\) span the Chow groups of \(\mathcal M_u^v\) as \(Z\) ranges over the chains in \((u,v)\). Note that the boundary divisors intersect transversely on the stack \cite[Theorem~4(4)]{Knutson}, so \([D_Z]=\prod_{z\in Z}[D_z]\) with multiplicity one. This proves the proposition.
\end{proof}

We need the following key geometric lemma.

\begin{lemma}\label{lem:geo-fix}
The \(T\)-fixed (geometric) points of \(\mathcal M_u^v\) are indexed by directed paths in \(\mathcal P_{u,v}\). At the point of \(\pi\), the restriction of \(c_1^T(\mathcal O(D_z))\) is \(t_{\pi,z}\), which is defined in \eqref{eq:path-difference}.
\end{lemma}

\begin{proof}
Recall that the $T$-invariant curves in $G/B$ are the root lines. For $x<s_\alpha x$, the root line joining these two flags has tangent weights $-\alpha$ at $x$ and $+\alpha$ at $s_\alpha x$. See for example \cite{GuilleminHolmZara06} for the root description of the moment graph. Each component of the source curve of a $T$-fixed stable map covers such a root line. At the initial end of this component, the $\mathbb C^*$-weight on the source is $1$, while that on the target is $m_\alpha:=\langle\alpha,\rho^\vee\rangle$. Hence the restriction of the stable map to this component has degree $m_\alpha$ and is given by $s\mapsto s^{m_\alpha}$ in endpoint coordinates, up to reparametrization. Conversely, the open orbit on each root line lies in the open Richardson variety indexed by its two endpoints, and its parametrization gives the corresponding cover. Gluing these covers via \eqref{eq:geo-chain}, we obtain a unique $T$-fixed isomorphism class for each directed reflection path.

Now equip $\mathcal O(D_z)$ with the linearization induced by its canonical section, which trivializes the line bundle away from $D_z$. At a fixed point corresponding to a path passing through $z$, the fiber of $\mathcal O(D_z)$ is the normal line to $D_z$. Let $\alpha$ and $\beta$ be the incoming and outgoing root labels at $z$, respectively. The tangent weights of the two branches at the node over $z$ are $+\alpha/m_\alpha$ and $-\beta/m_\beta$, respectively. Note that these are characters on a finite cover of $T$. Since the normal line is the tensor product of the two branch tangent lines \cite[Section~4.2(ii)]{Knutson}, the restriction of $c_1^T(\mathcal O(D_z))$ is $\alpha/m_\alpha-\beta/m_\beta=t_{\pi,z}$, as desired.
\end{proof}

We are ready to prove our main geometric result.

\begin{proof}[Proof of Theorem~\ref{thm:geometric}]
Firstly, we choose a one-parameter subgroup $H$ of \(T\) such that its fixed points on \(M_u^v\) are exactly the \(T\)-fixed points. Such a subgroup can be chosen by avoiding the finitely many weight coincidences in an equivariant projective embedding. Since \(\mathcal M_u^v\) is a smooth and proper stack with projective coarse moduli space, its Bia\l{}ynicki-Birula decomposition with respect to the $H$-action is filterable. See \cite[Theorem~5.27]{AlperHallRydh20} and \cite[Remark~3.6]{Skowera13}. By Lemma~\ref{lem:geo-fix}, each fixed component is a point with a finite stabilizer. Hence its real cohomology is concentrated in degree zero. Note that each attracting stratum of the BB decomposition is an affine fibration over its fixed component, so it contributes a single Borel--Moore homology class in twice its complex dimension. Applying the homology sequence to the filtration, we see that the fundamental classes of the stratum closures span the even homology, and the odd homology vanishes (cf.~\cite[Lemma~6 and its proof]{Oprea06}). Poincar\'e duality on the smooth proper stack now gives a surjective cycle map to \(H^{2\bullet}(\mathcal M_u^v)\) and \(H^{\rm odd}(\mathcal M_u^v)=0\). By Proposition~\ref{prop:geo-boundary}, the divisor classes \([D_z]\) generate this ring \(H^{2\bullet}(\mathcal M_u^v)\).

Note that the spectral sequence of the Borel fibration degenerates at the $E_2$ page by parity. In particular, the $T$-action on $\mathcal M_u^v$ is equivariantly formal and \(H_T^{2\bullet}(\mathcal M_u^v)\) is a finite free \(A\)-module, and reduction modulo \(A_+\) gives the ordinary cohomology \cite{GKM98}. The equivariant divisor classes lift the generators \([D_z]\). Applying the graded Nakayama lemma, we see that the homomorphism
\begin{equation} \label{eq:quotient map}
 A[x_z\mid u<z<v]\longrightarrow H_T^{2\bullet}(\mathcal M_u^v),\qquad x_z\longmapsto c_1^T(\mathcal O(D_z))   
\end{equation}
is surjective. By Borel equivariant cohomology localization and the freeness, the restriction to the fixed points is injective \cite[Section~1]{Brion98}. Note that each fixed component has equivariant cohomology \(A\) over \(\mathbb R\), since a finite stabilizer has no positive-degree real cohomology. By Lemma~\ref{lem:geo-fix}, the composite with restriction to the fixed point \(\pi\) is the evaluation \(x_z=t_{\pi,z}\). The kernel of the map \eqref{eq:quotient map} is therefore precisely the intersection in \eqref{eq:path-ideal}. Passing to \(A/A_+\cong\mathbb R\), we get the ideal \(\mathcal J_{u,v}\). By the comparison with \(Y_u^v\) in Section~\ref{sub:prelim}, we can identify the resulting presentations with those in Theorem~\ref{thm:geometric}.
\end{proof}

Recently, Bossinger, Gorsky and Simental \cite{BGS26} proved that the Richardson variety $X_u^v$ is toric if and only if the Bruhat interval $[u,v]$ is a lattice, which is also equivalent to the condition that $[u,v]$ contains no subinterval isomorphic to the Bruhat order on $S_3$. See also earlier work of Gorsky, Kim and Sherman-Bennett in type $A$ \cite{GKSB26}, and work of Gao and Gui for results on lattice Bruhat intervals in arbitrary Coxeter systems \cite{GG26}. Note that the Chow quotient of a toric variety by a torus action is again a toric variety \cite{KSZ91,BS92}. It follows that the Chow quotient of a Richardson variety whose Bruhat interval is isomorphic to $S_3$ provides the first example beyond the toric case. We finish this section with the following example. 

\begin{example} \label{ex:key geometric}
Let \(G:=\mathrm{PGL}_3\) with \(B\) upper triangular. The Weyl group is isomorphic to $S_3$ and we let \(s:=(12)\), \(t:=(23)\), and \(w_0:=sts\). Then the Richardson variety \(X_{\mathrm{id}}^{w_0}\) is the full flag variety \(\mathcal{F}l_3\). Note that a flag in the opposite Schubert cell \(C_{\mathrm{id}}\) is represented by a matrix
\[
  \begin{pmatrix}1&0&0\\ a&1&0\\ c&b&1\end{pmatrix}.
\]
It is not hard to check that this flag belongs to the open Richardson variety \(U_{\mathrm{id}}^{w_0}\) precisely when \(c(ab-c)\ne0\). The action of \(\chi(t)\) sends \((a,b,c)\) to \((ta,tb,t^2c)\). Setting \(c=1\), we get
\[
  \mathcal U_{\mathrm{id}}^{w_0}\simeq \bigl[\{(a,b)\in\mathbb A^2\mid ab\ne1\}/\mu_2\bigr],
\]
where the nontrivial element of the two-element group \(\mu_2\) sends \((a,b)\) to \((-a,-b)\). Since \(\operatorname{CH}_{\mu_2}^*(\mathbb A^2)=\operatorname{CH}^*(B\mu_2)=\mathbb R\), we  get \(\operatorname{CH}^*(\mathcal U_{\mathrm{id}}^{w_0})=\mathbb R\) by the Chow localization sequence. 

For $\mathcal{M}_{\mathrm{id}}^{w_0}$, the boundary divisors are \(D_s,D_t,D_{st},D_{ts}\). By \eqref{eq:geo-chain}, each of \(D_s,D_t\) meets each of \(D_{st},D_{ts}\) in one geometric point. These four points correspond to the four saturated paths from \(\mathrm{id}\) to \(w_0\). The remaining \(T\)-fixed point of $\mathcal{M}_{\mathrm{id}}^{w_0}$ corresponds to the edge \(\mathrm{id}\to w_0\) and is represented by \((a,b)=(0,0)\) on the slice \(c=1\). The orbit map of this flag is given by \(a=b=0\) and \(c=t^2\). Thus the stable map is a double cover of the root line \(C\) joining \(\mathrm{id}\) to \(w_0\), and its Chow cycle is \(2[C]\).

Let \(\alpha_s,\alpha_t\) be the simple roots and set \(\eta:=(\alpha_s-\alpha_t)/2\). We index each path from  \(\mathrm{id}\) to \(w_0\) by its interior vertices. By Lemma~\ref{lem:geo-fix}, we have the following restrictions to $T$-fixed points of $\mathcal{M}_{\mathrm{id}}^{w_0}$.
\[
\begin{array}{c|rrrr}
  & x_s & x_t & x_{st} & x_{ts}\\ \hline
  \varnothing & 0 & 0 & 0 & 0\\
  (s,st) & \eta & 0 & \eta & 0\\
  (s,ts) & 2\eta & 0 & 0 & -2\eta\\
  (t,st) & 0 & -2\eta & 2\eta & 0\\
  (t,ts) & 0 & -\eta & 0 & -\eta
\end{array}
\]

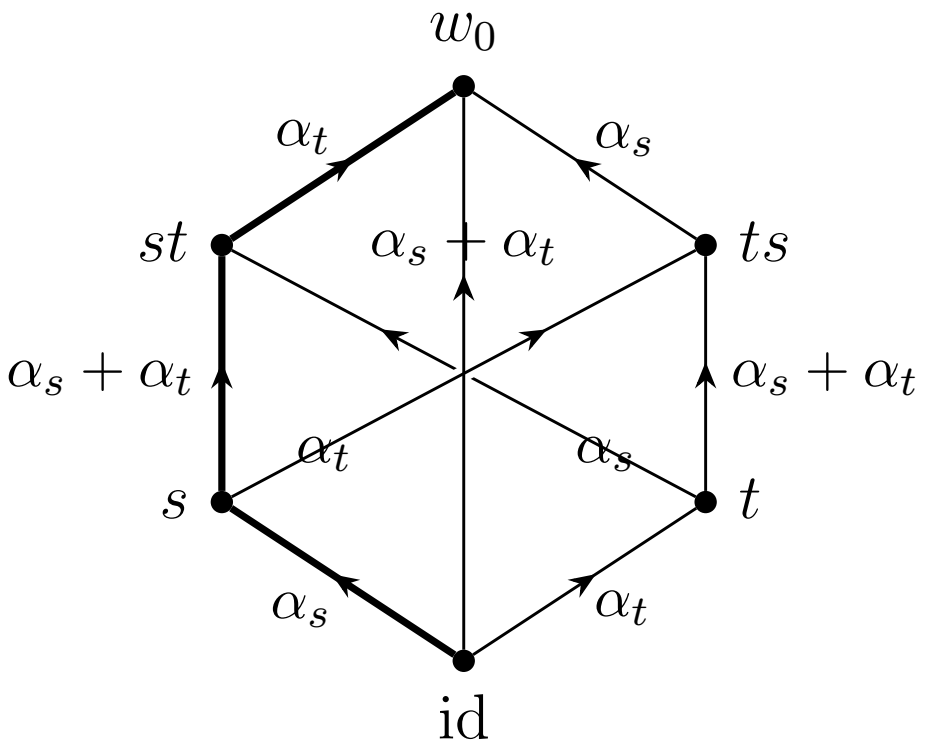
\begin{figure}[htbp]
\centering
\begin{tikzpicture}[
    vertex/.style={circle,fill=black,inner sep=0pt,outer sep=0pt,minimum size=4.2pt},
    directed/.style={line width=0.55pt,postaction={decorate},
        decoration={markings,mark=at position #1 with
            {\arrow{Stealth[length=5pt,width=4pt]}}}},
    chosen/.style={line width=1.35pt},
    root/.style={font=\small,inner sep=1.5pt}
]
    \node[vertex,label=below:{$\mathrm{id}$}] (id) at (0,0) {};
    \node[vertex,label=left:{$s$}]             (s)  at (-1.6,1.05) {};
    \node[vertex,label=right:{$t$}]            (t)  at ( 1.6,1.05) {};
    \node[vertex,label=left:{$st$}]            (st) at (-1.6,2.75) {};
    \node[vertex,label=right:{$ts$}]           (ts) at ( 1.6,2.75) {};
    \node[vertex,label=above:{$w_0$}]          (w0) at (0,3.8) {};

    \draw[directed=.68] (t) -- node[root,pos=.28,below right] {$\alpha_s$} (st);
    \draw[directed=.68,preaction={draw=white,line width=3pt}]
        (s) -- node[root,pos=.28,below left] {$\alpha_t$} (ts);
    \draw[directed=.55,chosen] (id) -- node[root,midway,below left] {$\alpha_s$} (s);
    \draw[directed=.55]        (id) -- node[root,midway,below right] {$\alpha_t$} (t);
    \draw[directed=.55,chosen] (s)  -- node[root,midway,left=3pt] {$\alpha_s+\alpha_t$} (st);
    \draw[directed=.55]        (t)  -- node[root,midway,right=3pt] {$\alpha_s+\alpha_t$} (ts);
    \draw[directed=.55,chosen] (st) -- node[root,midway,above left] {$\alpha_t$} (w0);
    \draw[directed=.55]        (ts) -- node[root,midway,above right] {$\alpha_s$} (w0);
    \draw[directed=.68] (id) -- node[root,pos=.68,above] {$\alpha_s+\alpha_t$} (w0);
\end{tikzpicture}
\caption{The Bruhat graph of \(S_3\), with the path through \(s\) and \(st\) in bold.}
\label{fig:bruhat-s3}
\end{figure}

For instance, in Figure~\ref{fig:bruhat-s3}, the labels along the path through \(s,st\) are \(\alpha_s,\alpha_s+\alpha_t,\alpha_t\), giving \(\eta\) at both nodes. The four columns generate the equivariant cohomology \(H_T^{2\bullet}(Y_{\mathrm{id}}^{w_0})\) as an \(A\)-subalgebra of \(A^5\), with \(A\) embedded diagonally. They give the linear relation \(x_s+x_{ts}=x_t+x_{st}\).

In the ordinary cohomology \(H^{2\bullet}(Y_{\mathrm{id}}^{w_0})\), the products of distinct boundary divisors satisfy
\[
x_sx_t=x_{st}x_{ts}=0,\qquad
2x_sx_{st}=x_sx_{ts}=x_tx_{st}=2x_tx_{ts},
\]
where the first relation comes from incomparable vertices, whose corresponding boundary divisors do not intersect. At the four boundary intersections, in the order displayed, the stable maps have automorphism groups of orders \(2,1,1,2\), since a component with label \(\alpha_s+\alpha_t\) has an automorphism group of order two. The corresponding point classes on \(\mathcal M_{\mathrm{id}}^{w_0}\) therefore have degrees \(1/2,1,1,1/2\). The five fixed points give Euler characteristic \(5\), so the Betti numbers of \(Y_{\mathrm{id}}^{w_0}\) in degrees \(0,2,4\) are \(1,3,1\), respectively. On the other hand, recall that by applying the path formula \eqref{eq:fmv-path-sum} for the corresponding Chow polynomial, we have
\[
H_{\mathrm{id},w_0}(q)=1+3q+q^2.
\]
\end{example}

\section{Equivariant and ordinary Chow rings of Bruhat intervals}\label{sec:Chow rings}
In this section, we prove the Cohen--Macaulayness of the equivariant Chow ring \(\widetilde{\mathrm{CH}}_{u,v}\) by constructing a homogeneous \(A\)-basis \(\{f_\pi\mid\pi\in\mathcal P_{u,v}\}\) with \(\deg f_\pi=k_\prec(\pi)\). In particular, this implies that the Hilbert series of the Chow ring \(\mathrm{CH}_{u,v}\) computes the Coxeter Chow polynomial by the path formula \eqref{eq:fmv-path-sum}. We also give a proof of the combinatorial invariance of the Coxeter Chow polynomials at the end of this section.

Fix \(u<v\) in a Coxeter system \((W,S)\). We use the geometric realization \(E\), the functional \(\lambda\), and the coefficient ring \(A=\operatorname{Sym}_{\mathbb R}(E)\) as in the introduction. We keep the same \(A\) on subintervals of \([u,v]\), adjoining polynomial variables as necessary when the support of the upper endpoint is smaller. 

\subsection{Local reflection orders and filtrations on equivariant Chow rings}\label{subsec:local-reflection-order}
The path formula \eqref{eq:fmv-path-sum} for \(H_{u,v}(q)\) uses a reflection order on the positive roots of \(W\). We introduce local reflection orders, whose definition depends only on the poset structure of \([u,v]\), to give a filtration of the equivariant Chow ring \(\widetilde{\mathrm{CH}}_{u,v}\). The following definition is essentially given by Dyer in \cite[Example~1.2 and~(3.4)]{DyerGraph91}.

\begin{definition}
A \emph{partial dihedral graph} $G$ is a directed graph whose vertex set admits a partition $V(G)=A_0\sqcup A_1\sqcup\cdots\sqcup A_m$ with $|A_0|,|A_m|\in\{0,1\}$ and $|A_i|=2$ for $0<i<m$, such that for $a_i\in A_i$ and $a_j\in A_j$, there is an edge $a_i\to a_j$ if and only if $j-i$ is a positive odd integer.
\end{definition}

\begin{definition}\label{def:dihedral-framing}
Let $G$ be a partial dihedral graph with vertex set $V(G)=A_0\sqcup A_1\sqcup\cdots\sqcup A_m$ as above. For each vertex $x$, let $<^x$ be a total order on the edges incident to $x$, including both incoming and outgoing edges. The family $(<^x)_{x\in V(G)}$ is called a \emph{dihedral framing} if the vertices of $G$ can be labeled by distinct elements of the dihedral group 
\[
    I_2(m)=\langle s,t\mid s^2=t^2=(st)^m=1\rangle
\]
so that each vertex in $A_i$ has length $i$ and, identifying each edge incident to $x$ by its other endpoint, the order at $x$ is given by
\[
    sx<^x stsx<^x ststsx<^x\cdots<^x tstx<^x tx.
\]
\end{definition}

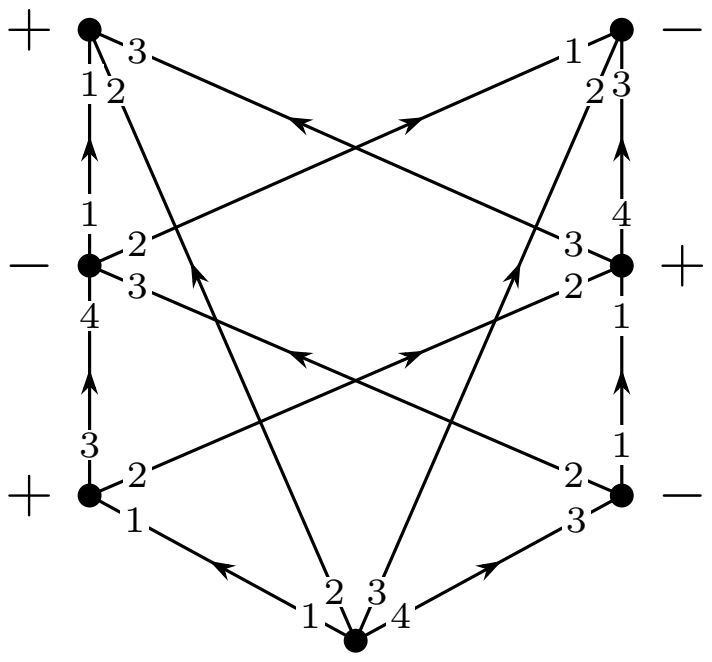
\begin{figure}[htbp]
\centering
\begin{tikzpicture}[
    scale=0.8,
    vertex/.style={circle,fill=black,inner sep=0pt,minimum size=4.5pt},
    rank/.style={font=\mdseries\fontsize{7}{8}\selectfont,text=black,
        fill=white,inner xsep=0.65pt,inner ysep=0.50pt,outer sep=0pt},
    vertical one/.style={rank,inner ysep=1.50pt},
    directed/.style={
        draw=black,line width=0.60pt,
        postaction={decorate},
        decoration={markings,
            mark=at position #1 with {\arrow{Stealth[length=4.8pt,width=3.2pt]}}}
    }
]
    \coordinate (a0) at (0,0);
    \coordinate (l1) at (-2.2,1.20);
    \coordinate (r1) at ( 2.2,1.20);
    \coordinate (l2) at (-2.2,3.10);
    \coordinate (r2) at ( 2.2,3.10);
    \coordinate (l3) at (-2.2,5.05);
    \coordinate (r3) at ( 2.2,5.05);

    \draw[directed=0.55] (a0) -- (l1);
    \draw[directed=0.55] (a0) -- (r1);
    \draw[directed=0.62] (a0) -- (l3);
    \draw[directed=0.62] (a0) -- (r3);

    \draw[directed=0.55] (l1) -- (l2);
    \draw[directed=0.63] (l1) -- (r2);
    \draw[directed=0.63] (r1) -- (l2);
    \draw[directed=0.55] (r1) -- (r2);

    \draw[directed=0.55] (l2) -- (l3);
    \draw[directed=0.63] (l2) -- (r3);
    \draw[directed=0.63] (r2) -- (l3);
    \draw[directed=0.55] (r2) -- (r3);

    \foreach \v in {a0,l1,r1,l2,r2,l3,r3} {\node[vertex] at (\v) {};}

    \node[rank] at ($(a0)!0.17!(l1)$) {1};
    \node[rank] at ($(a0)!0.08!(l3)$) {2};
    \node[rank] at ($(a0)!0.08!(r3)$) {3};
    \node[rank] at ($(a0)!0.17!(r1)$) {4};

    \node[rank] at ($(l1)!0.17!(a0)$) {1};
    \node[rank] at ($(l1)!0.09!(r2)$) {2};
    \node[rank] at ($(l1)!0.22!(l2)$) {3};

    \node[vertical one] at ($(r1)!0.22!(r2)$) {1};
    \node[rank] at ($(r1)!0.09!(l2)$) {2};
    \node[rank] at ($(r1)!0.17!(a0)$) {3};

    \node[vertical one] at ($(l2)!0.22!(l3)$) {1};
    \node[rank] at ($(l2)!0.09!(r3)$) {2};
    \node[rank] at ($(l2)!0.09!(r1)$) {3};
    \node[rank] at ($(l2)!0.22!(l1)$) {4};

    \node[vertical one] at ($(r2)!0.22!(r1)$) {1};
    \node[rank] at ($(r2)!0.09!(l1)$) {2};
    \node[rank] at ($(r2)!0.09!(l3)$) {3};
    \node[rank] at ($(r2)!0.22!(r3)$) {4};

    \node[vertical one] at ($(l3)!0.23!(l2)$) {1};
    \node[rank] at ($(l3)!0.10!(a0)$) {2};
    \node[rank] at ($(l3)!0.09!(r2)$) {3};

    \node[rank] at ($(r3)!0.09!(l2)$) {1};
    \node[rank] at ($(r3)!0.10!(a0)$) {2};
    \node[rank] at ($(r3)!0.23!(r2)$) {3};

    \node[inner sep=0pt] at ($(l3)+(-0.50,0)$) {$+$};
    \node[inner sep=0pt] at ($(r3)+( 0.50,0)$) {$\vphantom{+}-$};
    \node[inner sep=0pt] at ($(l2)+(-0.50,0)$) {$\vphantom{+}-$};
    \node[inner sep=0pt] at ($(r2)+( 0.50,0)$) {$+$};
    \node[inner sep=0pt] at ($(l1)+(-0.50,0)$) {$+$};
    \node[inner sep=0pt] at ($(r1)+( 0.50,0)$) {$\vphantom{+}-$};
\end{tikzpicture}
\caption{A dihedral framing on a partial dihedral graph.}
\label{fig:dihedral-framing}
\end{figure}

The dihedral framing of a partial dihedral graph $G$ is unique up to automorphisms of $G$. For $|V(G)|\geq 3$, there are $2^{m-1}$ distinct dihedral framings on the fixed vertex set. See Figure~\ref{fig:dihedral-framing} for an example.

Definition~\ref{def:dihedral-framing} is purely combinatorial. Note that the restriction of a dihedral framing on $G$ to the subgraph induced by any convex subset of $V(G)$ is still a dihedral framing. In fact, one may use any sufficiently large auxiliary dihedral group in Definition~\ref{def:dihedral-framing}.

To introduce the following important definition, we shall use the well-known fact that, for every plane $V\subseteq E$ spanned by roots and every $x\in[u,v]$, the subgraph of the Bruhat graph induced on $D_Vx\cap[u,v]$ is a partial dihedral graph.

\begin{definition}\label{def:local-reflection-order}
A \emph{local reflection order} on $[u,v]$ is a family $\sigma=(<_{\sigma}^x)_{u\leq x\leq v}$ of total orders on the edges incident to each vertex $x$ in the Bruhat graph of $[u,v]$, including both incoming and outgoing edges, such that for every plane $V\subseteq E$ spanned by two linearly independent roots and every $x\in[u,v]$, the restriction of $\sigma=(<_{\sigma}^x)_{u\leq x\leq v}$ to the induced graph on $D_Vx\cap[u,v]$ is a dihedral framing. We write $\Sigma_{u,v}$ for the set of all local reflection orders on $[u,v]$.
\end{definition}

Note that the set \(\Sigma_{u,v}\) is a combinatorial invariant of \([u,v]\). If \(\sigma\in\Sigma_{u,v}\), then \(\sigma|_{[a,b]}\in\Sigma_{a,b}\) for every subinterval \([a,b]\subseteq[u,v]\).

The following lemma is immediate from \cite[(2.1)--(2.2)]{Dyer93}.

\begin{lemma}\label{lem:dihedral-count}
Every reflection order \(\prec\) on \(\Phi^+\) induces a local reflection order $\sigma(\prec)$ on \([u,v]\) by comparing the root labels.
\end{lemma}

Given \(\sigma=(<_{\sigma}^x)\in\Sigma_{u,v}\), let \(<_{\sigma}\) denote the lexicographic order on \(\mathcal P_{u,v}\) obtained using \(<_{\sigma}^x\) at the first vertex \(x\) where the paths take different edges. An interior vertex \(z\) of a path \(\pi\) is called a \emph{descent} if the outgoing edge precedes the incoming edge in \(<_{\sigma}^z\). Write \(\operatorname{des}_\sigma(\pi)\) for the number of descents of \(\pi\) and similarly define 
\[
k_{\sigma}(\pi):=\frac{\ell(v)-\ell(u)-m}{2}+\operatorname{des}_\sigma(\pi)
\] where $m$ is the number of edges in $\pi$.

By \eqref{eq:path-ideal}, the evaluation map induces an embedding
\begin{equation}\label{eq:evaluation}
\widetilde{\mathrm{CH}}_{u,v}\hookrightarrow\prod_{\pi\in\mathcal P_{u,v}}A,\qquad x_z\longmapsto(t_{\pi,z})_{\pi\in\mathcal P_{u,v}}.
\end{equation}
We identify \(\widetilde{\mathrm{CH}}_{u,v}\) with the image of this map and write \(f(\pi)\) for the \(\pi\)-coordinate of \(f\in\widetilde{\mathrm{CH}}_{u,v}\). In geometric settings, this map corresponds to the localization to fixed points by Lemma~\ref{lem:geo-fix}.

For \(\sigma\in\Sigma_{u,v}\) and \(\pi\in\mathcal P_{u,v}\), define
\[
\widetilde{\mathrm{CH}}_{u,v}^{\le_{\sigma}\pi}:=\{f\in\widetilde{\mathrm{CH}}_{u,v}\mid \ f(\tau)=0\text{ for every }\tau\le_{\sigma}\pi\},
\]
\[
\widetilde{\mathrm{CH}}_{u,v}^{<_{\sigma}\pi}:=\{f\in\widetilde{\mathrm{CH}}_{u,v}\mid \ f(\tau)=0\text{ for every }\tau<_{\sigma}\pi\}.
\]
Evaluation at \(\pi\) gives an ideal
\begin{equation}\label{eq:path-value-ideal}
\widetilde{\mathrm{CH}}_{u,v}^{<_{\sigma}\pi}\big/\widetilde{\mathrm{CH}}_{u,v}^{\le_{\sigma}\pi}\ \simeq\ \mathfrak a_\pi^\sigma:=\{f(\pi)\mid f\in\widetilde{\mathrm{CH}}_{u,v}^{<_{\sigma}\pi}\}\subseteq A.
\end{equation}
For each line \(L=V\cap\ker\lambda\), where \(V\) is spanned by two distinct root labels in \([u,v]\), choose a nonzero \(\eta_L\in L\). We use the same choices on subintervals. Recall that we define \(\delta_V(e)\) for an edge \(e:x\to y\) in \eqref{eq:SCS}. Note that if \(\delta_V(e)>0\), then \([x,y]_V\) has rank at least three and contains two root labels spanning \(V\). For an edge \(e\) and a path \(\pi\), we define the following two elements in $A$:
\begin{equation}\label{eq:path-diagonal}
\Delta_e:=\prod_{V\ni\alpha(e),\ \delta_V(e)>0}\eta_{V\cap\ker\lambda}^{\,\delta_V(e)},\qquad\Delta_\pi^\sigma:=\left(\prod_{e\in\pi}\Delta_e\right)\left(\prod_{z\text{ a descent of }\pi}t_{\pi,z}\right).
\end{equation}
By Dyer's formula \eqref{eq:defect}, \(\deg\Delta_\pi^\sigma=\sum_{e\in\pi}\delta(e)+\operatorname{des}_\sigma(\pi)
=k_\sigma(\pi)\).

Write \(\mathfrak a_\pi^\prec:=\mathfrak a_\pi^{\sigma(\prec)}\) and \(\Delta_\pi^\prec:=\Delta_\pi^{\sigma(\prec)}\) for the local reflection order \(\sigma(\prec)\) induced by a reflection order \(\prec\).

\begin{proposition}\label{prop:path-divisibility}
For every \(\sigma\in\Sigma_{u,v}\) and \(\pi\in\mathcal P_{u,v}\), we have \(\mathfrak a_\pi^\sigma\subseteq(\Delta_\pi^\sigma)\).
\end{proposition}

In order to prove this key proposition, we introduce the following notation. Given $\nu\in E^*$, write $q_e:=\nu(\overline{\alpha(e)})\in\mathbb R$ for each edge $e$ in $[u,v]$. For $[a,b]\subseteq[u,v]$ and a path $\tau\in\mathcal{P}_{a,b}$, define
\[
    p_\tau:=\sum_{e:\,x\to y\text{ in }\tau}q_e\cdot(\mathbf e_y-\mathbf e_x)\in\mathbb R^{[u,v]},
\]
where $\mathbf e_x$ is the standard basis vector at $x$. 

We now begin with a technical lemma, which is a pure calculation in a dihedral Coxeter system.

\begin{lemma}\label{lem:ideal-inclusion-step1}
Let $[a,b]_V\subseteq[u,v]$ be a dihedral interval and denote by \(\mathcal P_{a,b}^V\) the set of directed paths from \(a\) to \(b\) in $[a,b]_V$. Let $n:=\ell_V(b)-\ell_V(a)$. Choose \(\nu\in E^*\) whose restriction to $V$ is linearly independent of \(\lambda|_V\). Then there exist $\lambda_{a,b}^\tau\in\mathbb R^*$ for $\tau\in\mathcal P_{a,b}^V$ such that
\begin{equation}\label{eq:dihedral-path-vanishing}
\sum_\tau\lambda_{a,b}^\tau P(p_\tau)=0
\end{equation}
for every polynomial \(P\in\mathbb R[X_x\mid x\in[a,b]_V]\) with \(\deg P<n-1\). To give an explicit formula for $\lambda_{a,b}^\tau$, define
\[
Q_x(T):=\prod_{e:\ y\rightarrow x\text{ in }[a,b]_V}(T-q_e) \quad \in \mathbb R[T] \quad\text{for } x\in[a,b]_V.
\]
For a path $\tau=(e_1,\ldots,e_m)\in\mathcal P_{a,b}^V$, also written as $a=x_0\rightarrow \cdots\rightarrow x_m=b$, write $q_i:=q_{e_i}$ for simplicity. Then we may take
\begin{equation}\label{eq:dihedral-path-weight}
\lambda_{a,b}^\tau:=\frac{1}{Q_b'(q_m)}\prod_{i=1}^{m-1}\frac{Q_{x_i}(q_{i+1})}{(q_{i+1}-q_i)Q_{x_i}'(q_i)}\in\mathbb{R}.
\end{equation}
Moreover, the coefficients $\lambda_{a,b}^\tau$ are unique up to a common scalar.
\end{lemma}

\begin{proof}
We first show that the coefficients $\lambda_{a,b}^\tau$ given by \eqref{eq:dihedral-path-weight} satisfy \eqref{eq:dihedral-path-vanishing}. Note that 
\[
Q_{x_i}'(q_i)=\prod_{e:\ y\rightarrow x_i,\ y\neq x_{i-1}}(q_i-q_e).
\]
In fact, both the numerators and denominators of $\lambda_{a,b}^{\tau}$ are products of terms of the form $(q_e-q_f)$ for edges $e$ and $f$. 

Use induction on $n$. The base case $n=1$ is vacuously true. Suppose \(n\ge2\) and assume that \eqref{eq:dihedral-path-vanishing} holds for every dihedral interval of rank \(r<n\) and every polynomial of degree \(<r-1\). Now consider a polynomial $P$ of degree $<n-1$. Since the coordinates of $p_{\tau}$ sum to $0$, we may assume that $P$ is a polynomial in the variables $X_z$ with $z\in(a,b]_V$. We may further assume that $P$ is a monomial in those variables.

For an arbitrary variable $T$, Lagrange interpolation to $1$ gives that, for fixed $x\in(a,b]_V$, 
\[
\sum_{e:\ y\rightarrow x}\frac{Q_x(T)}{(T-q_e)Q'_x(q_e)}=1.
\]
Repeatedly applying this formula along a path, we obtain that for each edge \(e:x\to b\), 
\[
\sum_{\tau\text{ ending in } e}\lambda_{a,b}^\tau=\frac{1}{Q_b'(q_e)}\sum_{\substack{\tau=(e_1,\ldots,e_m)\in\mathcal P_{a,b}^V\\ e_m=e,\ e_i:\ x_{i-1}\to x_i}}\prod_{i=1}^{m-1}\frac{Q_{x_i}(q_{i+1})}{(q_{i+1}-q_i)Q_{x_i}'(q_i)}=\frac{1}{Q_b'(q_e)}.
\]
Thus if $P\in\mathbb{R}[X_b]$ with \(\deg P<n-1\), by interpolating \(P\) at \(\{q_e\mid e:y\to b\}\), we have
\[
\sum_\tau\lambda_{a,b}^\tau P(p_\tau)=\sum_{e:\ y\to b}\frac{P(q_e)}{Q_b'(q_e)}=[X_b^{n-1}]P(X_b)=0.
\]

We may now assume that $P=X_zP_0$ with \(z\in(a,b)_V\). For \(x\in[z,b]_V\), define 
\[
B_x(T):=\prod_{\substack{e:\ y\to x,\\ y\in[a,b]_V\setminus[z,b]_V}}(T-q_e).
\]
For \(\tau\in\mathcal P_{a,b}^V\) passing through \(z\), write \(\tau=\tau^-\tau^+\) with \(\tau^-\in\mathcal P_{a,z}^V\) and \(\tau^+\in\mathcal P_{z,b}^V\). Then by analyzing the terms of \eqref{eq:dihedral-path-weight}, we have
\[
\frac{p_\tau(z)\lambda_{a,b}^\tau}{\lambda_{a,z}^{\tau^-}\lambda_{z,b}^{\tau^+}}=-\prod_{e:\ x\to y\text{ in }\tau^+}\frac{B_x(q_e)}{B_y(q_e)}.
\]

We compute these ratios more explicitly. Adopt the notation for the roots in $V$ in Section~\ref{subsec:Dyer}. We may identify the coset $D_Va$ with $D_V$, so that the edge joining $R^i$ and $R^js$ has label $\alpha_{R^{i+j}s}$ and value $q_{ij}:=\nu(\gamma_{i+j})/\lambda(\gamma_{i+j})$. Partition $[a,b]_V\setminus[z,b]_V$ into pairs of the form $(R^p,R^qs)$. For an edge $R^i\to R^js$, by \eqref{eq:dihedral-wedge}, we have
\[
\frac{B_{R^i}(q_{ij})}{B_{R^js}(q_{ij})}=\prod_{(R^p,R^qs)}\frac{q_{ij}-q_{iq}}{q_{ij}-q_{pj}}=\prod_{(R^p,R^qs)}\frac{\lambda(\gamma_{p+j})(\nu\wedge\lambda)(\gamma_j,\gamma_q)}{\lambda(\gamma_{i+q})(\nu\wedge\lambda)(\gamma_i,\gamma_p)},
\]
where $(\nu\wedge\lambda)(\gamma,\gamma')$ is the determinant $\nu(\gamma)\lambda(\gamma')-\nu(\gamma')\lambda(\gamma)$. Note that the numerator of each factor depends only on $R^js$ and the denominator only on $R^i$. For an edge $R^js\to R^i$, the ratio is the reciprocal of the above expression. Thus the product $\prod_{e:x\to y\text{ in }\tau^+}B_x(q_e)/B_y(q_e)$ depends only on the endpoints of $\tau^+$ and hence we can fix any path $\pi\in\mathcal P_{z,b}^V$. Finally, only paths through \(z\) contribute to the sum for \(P=X_zP_0\). By the induction hypothesis, we have
\[
\sum_\tau\lambda_{a,b}^\tau P(p_\tau)=-\left(\prod_{e:\ x\to y\text{ in }\pi}\frac{B_x(q_e)}{B_y(q_e)}\right)\sum_{\tau^-,\tau^+}\lambda_{a,z}^{\tau^-}\lambda_{z,b}^{\tau^+} P_0(p_{\tau^-}+p_{\tau^+})=0.
\]

For uniqueness, which will be used in Lemma~\ref{lem:hodge-arrow-sign}, let $(\widetilde{\lambda}_{a,b}^\tau)_\tau$ also satisfy \eqref{eq:dihedral-path-vanishing}. Fix a saturated path $\zeta\in\mathcal{P}_{a,b}^V$. Since $\lambda_{a,b}^\zeta\ne0$, we may subtract a multiple of $(\lambda_{a,b}^\tau)_\tau$ and assume $\widetilde{\lambda}_{a,b}^\zeta=0$. For $S\subseteq(a,b)_V$, let $X_S:=\prod_{z\in S}X_z$. Then $X_S(p_\tau)\ne0$ precisely when $\tau$ passes through every vertex in $S$.

We show that if two saturated paths $\zeta_1$ and $\zeta_2$ differ by a single diamond flip and $\widetilde{\lambda}_{a,b}^{\zeta_1}=0$, then $\widetilde{\lambda}_{a,b}^{\zeta_2}=0$. To see this, let \(S\subseteq(a,b)_V\) be the common interior vertices of $\zeta_1$ and $\zeta_2$. Taking $P=X_S$ in \eqref{eq:dihedral-path-vanishing}, we get \(\widetilde{\lambda}_{a,b}^{\zeta_1}X_S(p_{\zeta_1})+\widetilde{\lambda}_{a,b}^{\zeta_2}X_S(p_{\zeta_2})=0\), and hence $\widetilde{\lambda}_{a,b}^{\zeta_2}=0$. Since all saturated paths in $\mathcal{P}_{a,b}^V$ are connected by a sequence of diamond flips, we obtain $\widetilde{\lambda}_{a,b}^\tau=0$ for every such path \(\tau\). Now suppose that $\widetilde{\lambda}_{a,b}^\tau\ne0$ for some $\tau$. Choose such a path $\tau$ of maximal length and let $S'$ be the set of its interior vertices. Taking $P=X_{S'}$ in \eqref{eq:dihedral-path-vanishing}, we get $\widetilde{\lambda}_{a,b}^\tau X_{S'}(p_\tau)=0$, a contradiction. This proves the uniqueness up to a common scalar.
\end{proof}

We now incorporate a local reflection order $\sigma\in\Sigma_{u,v}$.

\begin{proof}[Proof of Proposition~\ref{prop:path-divisibility}]
Our goal is to show that $\Delta_{\pi}^{\sigma}\mid f(\pi)$ for $f\in\widetilde{\mathrm{CH}}_{u,v}$ satisfying $f(\tau)=0$ for every $\tau<_{\sigma}\pi$. Recall that $\Delta_\pi^\sigma$ is a product of linear factors. We fix one of them as $\eta$, and write $L=\mathbb R\eta$. Let $K$ be the multiplicity of $\eta$ in $\Delta_\pi^\sigma$. It suffices to show that $\eta^K\mid f(\pi)$.

A key idea of the proof is to split the path $\pi\in\mathcal P_{u,v}$ based on $L$. To do this, we put two consecutive edges $e$ and $e'$ in the same sub-path if $\mathrm{span}(L,\alpha(e))=\mathrm{span}(L,\alpha(e'))$, i.e. the normalized edge labels agree modulo $L$. Write \(\pi=\pi_1\cdots\pi_r\), where the \(\pi_j\)'s are the maximal consecutive sub-paths obtained this way, and let \(a_j,b_j\) be the endpoints of \(\pi_j\). By construction, at a vertex $z$ where two sub-paths $\pi_j$ and $\pi_{j+1}$ meet, we have $t_{\pi,z}\notin L$, so these endpoints do not contribute any multiplicities of $\eta$ in $\Delta_{\pi}^{\sigma}$. Let $V_j=\mathrm{span}(L,\alpha(e))$ for $e\in \pi_j$. Since $L\subseteq\ker\lambda$, each $V_j$ is a plane. If $V_j$ is not spanned by two linearly independent roots, then $\pi_j$ consists of a single edge, and we regard $[a_j,b_j]_{V_j}$ as a rank-one interval. Let \(k_j\) be the multiplicity of \(\eta\) in \(\Delta_{\pi_j}^{\sigma|_{[a_j,b_j]}}\), so \(K=\sum_{j=1}^r k_j\).

For each $j$, the sub-path $\pi_j$ lies in the dihedral interval $[a_j,b_j]_{V_j}$. Write \(\pi_j=(a_j=x_0\xrightarrow{e_1}x_1\to\cdots\xrightarrow{e_m}x_m=b_j)\) and $n:=\ell_{V_j}(b_j)-\ell_{V_j}(a_j)$. We have
\begin{equation}\label{eq:dihedral-path-degree}
k_j=\sum_{i=1}^m\delta_{V_j}(e_i)+\operatorname{des}_\sigma(\pi_j)=\frac{n-m}{2}+\operatorname{des}_\sigma(\pi_j).
\end{equation}

The restriction of \(\sigma\) to \([a_j,b_j]_{V_j}\) is a dihedral framing. In the notation of Definition~\ref{def:dihedral-framing}, mark each vertex of $(a_j,b_j)_{V_j}$ by $+$ if its reduced word begins with $s$, and by $-$ if its reduced word begins with $t$. See Figure~\ref{fig:dihedral-framing}. We see that the incoming edges precede the outgoing edges at a $+$ vertex, and the outgoing edges precede the incoming edges at a $-$ vertex. Thus, the descents of $\pi_j$ are precisely the $-$ vertices that it goes through. Moreover, at each vertex $x$, the targets of the outgoing edges from $x$, in the order given by this dihedral framing, always start with $+$ vertices with length increasing, potentially passing through $b_j$, then end with $-$ vertices with length decreasing. 

Fix $\nu\in E^*$ with $\nu(\eta)=1$. Since we are working inside a dihedral interval $[a,b]_V=[a_j,b_j]_{V_j}$, adopt the notations from Lemma~\ref{lem:ideal-inclusion-step1}, and set $q_0:=0$. Define the polynomial
\[
G_j:=\left(\prod_{\substack{1\le i<m\\x_i\text{ marked }+}}X_{x_i}\right)\left(\prod_{i=1}^{m}\prod_{\substack{e:\ x_{i-1}\to y\text{ in }[a,b]_V\\y\text{ marked }-,\ \ell_V(y)<\ell_V(x_i)}}\left(X_{x_{i-1}}-(q_{i-1}-q_e)\right)\right).
\]
We establish the following important combinatorial properties of $G_j$:
\begin{enumerate}[label=(\alph*),ref=(\alph*)]
\item \label{item:G-nonzero} \(G_j(p_{\pi_j})\ne0\);
\item \label{item:G-vanishing} \(G_j(p_{\tau_j})=0\) for \(\tau_j\in\mathcal P_{a,b}^V\) with \(\tau_j>_\sigma \pi_j\);
\item \label{item:G-degree} \(\deg G_j=\ell_V(b)-\ell_V(a)-1-k_j\).
\end{enumerate}
Property \ref{item:G-nonzero} follows directly from the definition of \(G_j\). For \ref{item:G-vanishing}, suppose that \(\tau_j>_\sigma\pi_j\) first differs from \(\pi_j\) at \(x_{i-1}\) along an edge \(e:x_{i-1}\to y\). By the order of outgoing edges described above, if \(\ell_V(y)\geq\ell_V(x_i)\), then \(x_i\) is marked \(+\) and \(\tau_j\) cannot pass through \(x_i\). Otherwise, \(y\) must be marked \(-\). In the former case, \(p_{\tau_j}(x_i)=0\), and in the latter case, \(p_{\tau_j}(x_{i-1})=q_{i-1}-q_e\). Thus \(G_j(p_{\tau_j})=0\). For \ref{item:G-degree}, the first product has \(m-1-\operatorname{des}_\sigma(\pi_j)\) factors, and for each \(i\), the inner product has \(\delta_V(e_i)\) factors. Hence by \eqref{eq:dihedral-path-degree} we have
\[
    \deg G_j=m-1-\operatorname{des}_\sigma(\pi_j)+\sum_{i=1}^m\delta_V(e_i)=n-1-k_j.
\]

Using the polynomial \(G_j\) constructed above, we define \(\mu_j:\mathcal P_{a,b}^V\to\mathbb R\) by
\[
\mu_j(\tau_j):=\frac{\lambda_{a,b}^{\tau_j}G_j(p_{\tau_j})}{\lambda_{a,b}^{\pi_j}G_j(p_{\pi_j})}.
\]
We similarly establish the following properties of \(\mu_j\):
\begin{enumerate}[label=(\roman*),ref=(\roman*)]
\item \label{item:mu-normalization} \(\mu_j(\pi_j)=1\);
\item \label{item:mu-vanishing} \(\mu_j(\tau_j)=0\) for \(\tau_j>_\sigma\pi_j\);
\item \label{item:mu-annihilation} \(\displaystyle\sum_{\tau_j\in\mathcal P_{a,b}^V}\mu_j(\tau_j)P(p_{\tau_j})=0\) for every polynomial \(P\) with \(\deg P<k_j\).
\end{enumerate}
Properties \ref{item:mu-normalization} and \ref{item:mu-vanishing} follow directly from the definition of \(\mu_j\) and properties \ref{item:G-nonzero} and \ref{item:G-vanishing} of \(G_j\). For \ref{item:mu-annihilation}, by property \ref{item:G-degree}, we have \(\deg(G_jP)<n-1\) whenever \(\deg P<k_j\). Applying \eqref{eq:dihedral-path-vanishing} in Lemma~\ref{lem:ideal-inclusion-step1} to \(G_jP\), we get the desired identity.

Finally, combining the properties of \(\mu_j\), we claim that
\begin{equation}\label{eq:path-weighted-divisibility}
f(\pi)=\sum_{\tau_1,\ldots,\tau_r}\left(\prod_{j=1}^r\mu_j(\tau_j)\right)f(\tau)\in(\eta^K),
\end{equation}
where the sum runs over all \(\tau_j\in\mathcal P_{a_j,b_j}^{V_j}\) for \(1\le j\le r\), and \(\tau=\tau_1\cdots\tau_r\). By \ref{item:mu-normalization}, the coefficient of \(f(\pi)\) is \(1\), while every other summand vanishes since either \(\mu_j(\tau_j)=0\) for some \(j\) by \ref{item:mu-vanishing}, or \(\tau<_\sigma\pi\). Hence the equality follows.

To prove the containment, let \(F\in A[x_z\mid u<z<v]\) be a  representative of \(f\). Since \(t_{\tau,z}-t_{\pi,z}\in\mathbb R\eta\) and \(\nu(\eta)=1\), we have
\[
    t_{\tau,z}-t_{\pi,z}=\eta\cdot\nu(t_{\tau,z}-t_{\pi,z})=\eta(p_{\tau}(z)-p_{\pi}(z))=\eta\sum_{j=1}^r\bigl(p_{\tau_j}(z)-p_{\pi_j}(z)\bigr),
\]
where we regard $p_{\tau_j}$ and $p_{\pi_j}$ as vectors in $\mathbb R^{[u,v]}$. Thus
\[
f(\tau)=F\left(t_{\pi,z}+\eta\sum_{j=1}^r\bigl(p_{\tau_j}(z)-p_{\pi_j}(z)\bigr)\;\middle|\; u<z<v\right).
\]
Hence we may expand \(f(\tau)\) as a sum of terms of the form \(c\eta^{d_1+\cdots+d_r}\prod_{j=1}^r P_j(p_{\tau_j})\), where \(c\in A\) and \(\deg P_j=d_j\). By \eqref{eq:path-weighted-divisibility}, it suffices to show that
\[
c\eta^{d_1+\cdots+d_r}\prod_{j=1}^r\left(\sum_{\tau_j}\mu_j(\tau_j)P_j(p_{\tau_j})\right)\in(\eta^K).
\]
Indeed, either \(\sum_{j=1}^r d_j\geq K\), in which case the expression is divisible by \(\eta^K\), or \(d_j<k_j\) for some \(j\), in which case the corresponding factor vanishes by \ref{item:mu-annihilation}. Hence \(\eta^K|f(\pi)\), which completes the proof.
\end{proof}

Write \(M_i\) for the homogeneous component of degree \(i\) of a graded \(A\)-module \(M\). For every \(\sigma\in\Sigma_{u,v}\) and \(j\geq0\), \eqref{eq:path-value-ideal} and Proposition~\ref{prop:path-divisibility} imply that
\begin{equation}\label{eq:path-hilbert-bound}
    \dim_{\mathbb R}(\widetilde{\mathrm{CH}}_{u,v})_j
    =\sum_{\pi\in\mathcal P_{u,v}}\dim_{\mathbb R}(\mathfrak a_\pi^\sigma)_j
    \leq\sum_{\pi\in\mathcal P_{u,v}}\dim_{\mathbb R}A_{j-k_\sigma(\pi)}.
\end{equation}

\subsection{A homogeneous basis for the equivariant Chow ring}\label{subsec:homogeneous-basis}

\begin{proposition}\label{prop:path-basis}
For every reflection order \(\prec\) and every \(\pi\in\mathcal P_{u,v}\), we have \(\mathfrak a_\pi^\prec=(\Delta_\pi^\prec)\). Moreover, \(\widetilde{\mathrm{CH}}_{u,v}\) has a homogeneous \(A\)-basis \((f_\pi)_{\pi\in\mathcal P_{u,v}}\) such that
\[
f_\pi(\tau)=0\text{ for }\tau<_{\sigma(\prec)}\pi,\qquad f_\pi(\pi)=\Delta_\pi^\prec,\qquad \deg f_\pi=k_\prec(\pi).
\]
\end{proposition}

\begin{proof}
In fact, the first sentence of the proposition statement implies the existence of such a basis, by the construction of the ideal $\mathfrak a_\pi^\prec$ in \eqref{eq:path-value-ideal}. Specifically, if $\mathfrak a_\pi^\prec=(\Delta_\pi^\prec)$ for all $\pi$, the polynomial $\Delta_\pi^\prec$ is in  $\mathfrak a_\pi^\prec$. Hence we may choose a homogeneous \(f_\pi\in\widetilde{\mathrm{CH}}_{u,v}^{<_{\sigma(\prec)}\pi}\)  with \(\deg f_\pi=k_\prec(\pi)\) and \(f_\pi(\pi)=\Delta_\pi^\prec\). Since \(f_\pi(\pi)\) generates the corresponding successive quotient \(\widetilde{\mathrm{CH}}_{u,v}^{<_{\sigma(\prec)}\pi}\big/\widetilde{\mathrm{CH}}_{u,v}^{\le_{\sigma(\prec)}\pi}\) over \(A\), the family \((f_\pi)_{\pi\in\mathcal P_{u,v}}\) forms an \(A\)-basis of \(\widetilde{\mathrm{CH}}_{u,v}\).

We then proceed by induction on $\ell(v)-\ell(u)$ to show that for every reflection order $\prec$, $\mathfrak a_\pi^\prec=(\Delta_\pi^\prec)$ for all $\pi\in\mathcal P_{u,v}$. The case $\ell(v)-\ell(u)=1$ is immediate. Now assume $\ell(v)-\ell(u)\geq2$ and that the proposition holds on every proper subinterval of $[u,v]$.

For convenience, we show that if $\mathfrak a_\pi^\prec=(\Delta_\pi^\prec)$ for all $\pi$, then $\mathfrak a_\pi^{\prec'}=(\Delta_\pi^{\prec'})$ for another reflection order $\prec'$. This is because $\mathfrak a_\pi^\prec=(\Delta_\pi^\prec)$ implies that equality holds in \eqref{eq:path-hilbert-bound} for $\sigma(\prec)$ and every $j\ge0$. Since the RHS's of \eqref{eq:path-hilbert-bound} for $\sigma(\prec)$ and $\sigma(\prec')$ are equal by \eqref{eq:fmv-path-sum}, equality also holds in \eqref{eq:path-hilbert-bound} for $\sigma(\prec')$ and every $j\ge0$, and hence $\mathfrak a_\pi^{\prec'}=(\Delta_\pi^{\prec'})$ for all $\pi$.

Now, it suffices to pick a specific reflection order $\prec$ and prove $\mathfrak a_\pi^\prec=(\Delta_\pi^\prec)$ for all $\pi$. Write $N(w):=\{\alpha\in\Phi^+\mid w^{-1}\alpha\in-\Phi^+\}$ for the \emph{(left) inversion set} of $w\in W$. Choose a reflection order \(\prec\) with \(N(v)\) as an initial section \cite[Lemma~2.11]{Dyer93}. Our strategy is to construct another $A$-linearly independent family \(F_\pi\in(\widetilde{\mathrm{CH}}_{u,v})_{k_{\prec}(\pi)}\) for all \(\pi\in\mathcal P_{u,v}.\) Once they are found, their \(A\)-span is a graded free submodule of \(\widetilde{\mathrm{CH}}_{u,v}\), and then
\[
    \dim_{\mathbb R}(\widetilde{\mathrm{CH}}_{u,v})_j\geq\sum_{\pi\in\mathcal P_{u,v}}\dim_{\mathbb R}A_{j-k_\prec(\pi)}
\]
for every \(j\geq0\). This forces equality in \eqref{eq:path-hilbert-bound} for $\sigma(\prec)$, and hence $\mathfrak a_\pi^\prec=(\Delta_\pi^\prec)$ for all $\pi$.

The construction for $F_{\pi}$'s is technical. Write \(\sigma:=\sigma(\prec)\). Choose \(\nu\in E^*\) taking distinct values on \(\{\overline{\alpha(e)}\mid e\text{ is an edge in }[u,v]\}\). For \(a<z<b\), we have \(p_\tau(z)=\nu(t_{\tau,z})\). We construct a family of auxiliary polynomials $P_{\pi}\in\mathbb R[X_z\mid a<z<b]\subseteq\mathbb R[X_z\mid u<z<v]$ for all $\pi\in\mathcal P_{a,b}$ for $[a,b]\subseteq[u,v]$, such that
\begin{equation}\label{eq:path-interpolation}
    \deg P_\pi\leq k_\prec(\pi),\quad P_\pi(p_\pi)=1,\quad P_\pi(p_\tau)=0\text{ for }\tau<_\sigma\pi\text{ with }\tau,\pi\in\mathcal P_{a,b}.
\end{equation}
To do this, if $\pi\in\mathcal P_{a,b}$ with $[a,b]\subsetneq[u,v]$, by induction, we set $P_\pi=\widetilde f_\pi/\Delta_\pi^\prec(\nu)$, where $(f_{\pi})_{\pi\in\mathcal P_{a,b}}$ is a homogeneous $A$-basis as in the proposition, and $\widetilde f_{\pi}\in\mathbb R[X_z\mid a<z<b]$ is obtained by evaluating the coefficients of a homogeneous polynomial representative of $f_\pi$ at $\nu$. We then construct $P_{\pi}$ for $\pi\in\mathcal P_{u,v}$. If \(\pi\) has a descent at \(z\), write \(\pi=\pi^-\pi^+\) with \(\pi^-\in\mathcal P_{u,z}\) and \(\pi^+\in\mathcal P_{z,v}\). Set $P_\pi=P_{\pi^-}X_zP_{\pi^+}/p_\pi(z).$ One can easily verify that \(P_\pi\) also satisfies \eqref{eq:path-interpolation}.

It remains to consider an increasing path \(\pi=(u=:x_0\xrightarrow{e_1}x_1\to\cdots\xrightarrow{e_m}x_m:=v)\). Write \(\alpha_i:=\alpha(e_i)\), \(q_i:=q_{e_i}\), and \(q_0:=0\). Then \(k_\prec(\pi)=\sum_{i=1}^m\delta(e_i)\). To construct \(P_\pi\) edge by edge, we first show that we may allow \(P_\pi\in\mathbb R[X_z\mid u\leq z<v]\) in \eqref{eq:path-interpolation}. Choose \(\beta\in N(v^{-1})\setminus N(u^{-1})\). For an edge \(e:x\to y\) with root label \(\alpha\), since \(y\beta-x\beta=s_\alpha(x\beta)-x\beta\in\mathbb R\alpha\), we have \(y\beta-x\beta=(\lambda(y\beta)-\lambda(x\beta))\overline{\alpha}\). Summing along any \(\tau\in\mathcal P_{u,v}\), we get
\[
\sum_{y\in[u,v]}\lambda(y\beta)p_\tau(y)=\nu(v\beta-u\beta),\qquad\sum_{y\in[u,v]}p_\tau(y)=0.
\]
Since \(\lambda(u\beta)>0>\lambda(v\beta)\), there exists \(L_u\in\mathbb R[X_z\mid u<z<v]\) such that \(\deg L_u\le1\) and \(L_u(p_\tau)=p_\tau(u)=X_u(p_\tau)\) for all \(\tau\in\mathcal P_{u,v}\). Hence we may replace \(X_u\) by \(L_u\) in \(P_\pi\).

We construct \(P_\pi\) by recursively defining \(J_i\in\mathbb R[X_z\mid u\leq z<v]\) for \(0\leq i\leq m\) such that
\[
\deg J_i\leq k_\prec(\pi),\qquad J_i(p_\tau)=
    \begin{cases}
        1 & \text{if \(\tau\) begins with \(e_1,\ldots,e_i\)},\\
        0 & \text{otherwise}
    \end{cases}
\quad(\tau\leq_\sigma\pi).
\]
Clearly, \(J_0=1\) and we may take \(P_\pi=J_m\) once the construction is complete.

Let \(\pi^-=(e_1,\ldots,e_{i-1})\) and take $P_{\pi^-}$ as above. Let \(E_i=\{e:x_{i-1}\to y\mid y\leq v,\ \alpha(e)\prec\alpha_i\}\), \(b_i:=|E_i|\) and define
\begin{equation}\label{eq:prefix-indicator}
    h(T)=\prod_{e\in E_i}\frac{T-q_{i-1}+q_e}{q_e-q_i},\qquad J_i=h(0)J_{i-1}+P_{\pi^-}\bigl(h(X_{x_{i-1}})-h(0)\bigr).
\end{equation}
For \(\tau\leq_\sigma\pi\) beginning with \(e_1,\ldots,e_{i-1}\), we have \(J_i(p_\tau)=h(p_\tau(x_{i-1}))\), which equals \(1\) if the next edge is \(e_i\) and \(0\) otherwise. For any other \(\tau\leq_\sigma\pi\), we have \(J_{i-1}(p_\tau)=0\) and either \(p_\tau(x_{i-1})=0\) or \(P_{\pi^-}(p_\tau)=0\), so \(J_i(p_\tau)=0\).

By \eqref{eq:prefix-indicator}, \(\deg J_i\leq\max\{\deg J_{i-1},\deg P_{\pi^-}+b_i\}\). We now prove \(b_i\leq\sum_{j=i}^m\delta(e_j)\), which implies that \(\deg J_i\leq k_\prec(\pi)\). For \(\alpha\in N(v)\), define \(n_\alpha(y):=\#\{\gamma\in\Phi^+\mid \gamma\prec\alpha,\ y<s_\gamma y\}.\) By \cite[Proposition~2.14]{Dyer93}, we obtain \(n_{\alpha_j}(x_{j-1})-n_{\alpha_j}(x_j)=\delta(e_j)\). Since \(N(v)\) is an initial section of \(\prec\), we have \(n_{\alpha_m}(v)=0\). It follows that
\[
\begin{aligned}
    \sum_{j=i}^m\delta(e_j) &=\sum_{j=i}^m    \bigl(n_{\alpha_j}(x_{j-1})-n_{\alpha_j}(x_j)\bigr)\\
    &\geq \sum_{j=i}^{m-1} \bigl(n_{\alpha_j}(x_{j-1})-n_{\alpha_{j+1}}(x_j)\bigr)+n_{\alpha_m}(x_{m-1})\\
    &=n_{\alpha_i}(x_{i-1})\geq b_i,
\end{aligned}
\]
which proves the desired inequality and constructs the  family $P_{\pi}\in\mathbb R[X_z\mid u<z<v]$ for all $\pi\in\mathcal P_{u,v}$.

Finally, we use the polynomials \(P_\pi\) satisfying \eqref{eq:path-interpolation} to construct the desired \(A\)-linearly independent family \((F_\pi)_{\pi\in\mathcal P_{u,v}}\). Write \(P_\pi=\sum_{d=0}^{k_\prec(\pi)}P_d\), where \(P_d\) is homogeneous of degree \(d\), and choose \(\xi\in A_1=E\) with \(\nu(\xi)=1\). Now we define the homogeneous class
\[
F_\pi:=\sum_{d=0}^{k_\prec(\pi)}\xi^{k_\prec(\pi)-d}P_d((x_z)_z)\quad\in(\widetilde{\mathrm{CH}}_{u,v})_{k_\prec(\pi)}.
\]
Then it satisfies \(F_\pi(\tau)(\nu)=P_\pi(p_\tau)\). By the upper-triangularity in \eqref{eq:path-interpolation}, the vectors \((F_\pi(\tau)(\nu))_\tau\) are linearly independent over \(\mathbb R\), so the \(F_\pi\)'s are linearly independent over \(A\). This completes the proof.
\end{proof}

\begin{proof}[Proof of Theorems~\ref{thm:free} and~\ref{thm:hilbert}]
By Proposition~\ref{prop:path-basis}, as graded \(A\)-modules, we have
\[
\widetilde{\mathrm{CH}}_{u,v}\simeq\bigoplus_{\pi\in\mathcal P_{u,v}} A(-k_\prec(\pi)),
\]
where \(A(-k)\) has a generator in degree \(k\). Thus the ring $\widetilde{\mathrm{CH}}_{u,v}$ is finite free over $A$ of rank \(|\mathcal P_{u,v}|\). A basis of \(E=A_1\) gives a system of parameters and a regular sequence, so the ring is Cohen--Macaulay of Krull dimension \(\dim E\). Every linear system of parameters is therefore regular \cite[Section~2.1]{BrunsHerzog98} and gives the same Hilbert series upon reduction. Reducing modulo \(A_+\) as in \eqref{eq:Chow} gives
\[
 \operatorname{Hilb}(\mathrm{CH}_{u,v},q)=\sum_{\pi\in\mathcal P_{u,v}}q^{k_\prec(\pi)}=H_{u,v}(q)
\]
by the path formula~\eqref{eq:fmv-path-sum}. 
\end{proof}

\subsection{Combinatorial invariance of Coxeter Chow polynomials}
\label{subsec:CIC!}\label{sec:CIC!}

\begin{proposition}\label{prop:chow-minimum}
For every real \(0<q<1\), we have
\[
 H_{u,v}(q)=\min_{\sigma\in\Sigma_{u,v}}\sum_{\pi\in\mathcal P_{u,v}}q^{k_\sigma(\pi)}.
\]
\end{proposition}

\begin{proof}
Fix \(\sigma\in\Sigma_{u,v}\). Multiplying \eqref{eq:path-hilbert-bound} by \(q^j\) and summing over \(j\), we get
\[
 \operatorname{Hilb}(A,q)H_{u,v}(q)\le \operatorname{Hilb}(A,q)\sum_{\pi\in\mathcal P_{u,v}}q^{k_\sigma(\pi)}
\]
by Theorems~\ref{thm:free} and~\ref{thm:hilbert}. For \(0<q<1\), we may divide by \(\operatorname{Hilb}(A,q)=(1-q)^{-\dim E}\). A reflection order induces a local reflection order by Lemma~\ref{lem:dihedral-count} and gives equality by the path formula~\eqref{eq:fmv-path-sum}.
\end{proof}

\begin{proof}[Proof of Corollary~\ref{cor:cic}]
Recall that the Bruhat graph can be reconstructed from the corresponding Bruhat interval \cite{DyerGraph91}. It follows that \(\varphi\) identifies \(\Sigma_{x,y}\) with \(\Sigma_{\varphi(x),\varphi(y)}\), preserving path lengths, descents, and the interval rank. By Proposition~\ref{prop:chow-minimum}, the two Chow polynomials agree for every \(0<q<1\). Thus the two Chow functions are equal. As observed in \cite[Theorem 6.16]{FMV}, the Kazhdan--Lusztig--Stanley function determines and is determined by the corresponding kernel, and the kernel determines and is determined by the corresponding Chow function. This finishes the proof.
\end{proof}

\section{Hodge theory for Chow rings of Bruhat intervals}\label{sec:Hodge}
To simplify notation, in this section we write \(\widetilde B:=\widetilde{\mathrm{CH}}_{u,v}\) and \(B:=\mathrm{CH}_{u,v}\) for $u<v$ in a Coxeter system $(W,S)$, and set \(d:=\ell(v)-\ell(u)-1\). We first determine the degree map \eqref{eq:degree} on saturated chains. Then we use the two path bases induced by opposite reflection orders to prove Poincar\'e duality and compute the signature in the middle degree. For the Lefschetz theorem and the Hodge--Riemann relations, we restrict to paths through \(z\) for $u<z<v$, where the ring is \(\mathrm{CH}_{u,z}\otimes_{\mathbb R}\mathrm{CH}_{z,v}\), and use results of Adiprasito--Huh--Katz on tensor products of Poincar\'e duality algebras \cite[Section~7.2]{AHK18}.

\subsection{The degree map and restriction to subintervals}
We first justify the definition of the degree map, which essentially follows from a result of Dyer \cite[Proposition~4.3]{Dyer93}.

\begin{proposition}\label{prop:hodge-degree}
For \(u<v\) in a Coxeter system $(W,S)$, there is a unique linear map
\(\deg:B^d\longrightarrow\mathbb R\) satisfying \eqref{eq:degree}.
Furthermore, $\deg$ is an isomorphism and \(B^j=0\) for \(j>d\).
\end{proposition}

\begin{proof}
Fix a reflection order \(\prec\). By the path degree formula \eqref{eq:path-degree}, a path has degree at most \(d\), with equality precisely for a descending saturated path. It is well-known that there is exactly one such path \(\pi\) \cite[Proposition~4.3]{Dyer93}. Thus \(B^d\) is one-dimensional by Proposition~\ref{prop:path-basis}. Note that the product of the \(x_z\) at the interior vertices of \(\pi\) is supported on \(\pi\) and has value \(\Delta_\pi^\prec\) there. Its coefficient at \(f_\pi\) is therefore \(1\), so this product has nonzero image in \(B^d\).

Now consider two saturated paths connected by a diamond flip, with middle vertices $z,z'$ and successive labels $(\alpha,\beta)$, $(\alpha',\beta')$ in the resulting diamond. Note that we have the identity $s_\beta s_\alpha=s_{\beta'}s_{\alpha'}$ and the four roots are in one dihedral plane $V$ \cite[Lemma~3.1]{DyerGraph91}. In the notation of Section~\ref{subsec:Dyer}, since $(R^js)(R^is)=R^{j-i}$, the two pairs of labels differ by a common shift. Hence by \eqref{eq:dihedral-wedge}, we have $\alpha\wedge\beta=\pm\alpha'\wedge\beta'$. Since one side of the diamond is increasing and the other is decreasing \cite[Lemma~4.1(i)]{Dyer93}, we have $\alpha\wedge\beta=-\alpha'\wedge\beta'$. Contracting the exterior-product identity with $\lambda$, we have
\[
p(\overline\alpha-\overline\beta)=-p'(\overline{\alpha'}-\overline{\beta'}),\quad \text{where }p=\lambda(\alpha)\lambda(\beta),\quad p'=\lambda(\alpha')\lambda(\beta').
\]

Let \(F\) be the product of the \(x_y\) at the common interior vertices of the two paths. It is clear that only the two saturated paths can contribute to \(F\). Evaluation on the two paths now gives
\[
F(px_z-p'x_{z'})=p(\overline\alpha-\overline\beta)F.
\]
After reduction modulo \(A_+\), the RHS vanishes. Replacing a descent by the increasing side of its diamond decreases the path in lexicographic order. Repeating this operation connects every saturated path to the unique increasing one. Hence 
\[
\bigl(\prod_{e\in C}\lambda(\alpha(e))\bigr)\prod_{z\in C^\circ}x_z
\]
is the same nonzero element for every saturated chain \(C\), where \(C^\circ:=C\setminus\{u,v\}\). Sending this element to \(1\), we get the required map.
\end{proof}

Extend \(\deg\) by zero outside degree \(d\). We can then lift it uniquely to a homogeneous \(A\)-linear map 
\[
\operatorname{tr}:\widetilde B\longrightarrow A
\]
of degree \(-d\), which we call the \emph{trace map}. That is, all basis elements of Proposition~\ref{prop:path-basis} below degree \(d\) map to zero, and the value on the remaining element is prescribed by \(\deg\).

Next, we want to consider the corresponding rings and degree maps associated to a path $\pi \in \mathcal P_{u,v}$. For a function \(a:[u,v]\to\mathbb R\), define $X(a)\in\prod_{\pi\in\mathcal P_{u,v}}A$ by
\begin{equation}\label{eq:hodge-function}
 X(a)(\pi)=\sum_{e:x\to y\ {\rm in}\ \pi}(a_y-a_x)\overline{\alpha(e)}.
\end{equation}
Note that for the indicator function of \(\{z\}\), where $u<z<v$, this is just \(x_z\). Hence if $a_u=a_v=0$, then $X(a)=\sum_{u<z<v}a_zx_z\in\widetilde B$ under the identification induced by the evaluation map \eqref{eq:evaluation}. We claim that for the height function \(h\) defined in \eqref{eq:height}, this class is the constant \(\xi_v-\xi_u\in E\), where \(\xi_x:=\sum_{\gamma>0,\ x^{-1}\gamma<0}\gamma\). Indeed, since \(\xi_{xs}=\xi_x+x\alpha_s\) for \(s\in S\), we have 
\[
\xi_{xy}=\xi_x+x\xi_y.
\]
Since \((1+s_\alpha)\xi_{s_\alpha}=0\) for a positive root $\alpha$, the difference \(\xi_{s_\alpha x}-\xi_x\) lies on \(\mathbb R\alpha\). For each edge \(e:x\to y\) with $\alpha=\alpha(e)$, by applying $\lambda$, we have
\[
\xi_y-\xi_x=(h_y-h_x)\overline{\alpha(e)}.
\]
Summing over the edges of $\pi$, we obtain $X(h)(\pi)=\xi_v-\xi_u$. By \eqref{eq:hodge-function}, for the constant function $\mathbf{1}$, we have $X(\mathbf{1})=0$. Since $h_u\neq h_v$, every function $a$ is a linear combination of $h$, $\mathbf{1}$, and a function vanishing at $u$ and $v$. Hence $X(a)\in\widetilde B$ for every function $a$.

For a chain \(Z=\{z_1<\cdots<z_s\}\) in \((u,v)\), we write \(z_0:=u,\ z_{s+1}:=v\), and let
\[
\widetilde B_Z:=\widetilde{\mathrm{CH}}_{u,z_1}\otimes_A\cdots\otimes_A\widetilde{\mathrm{CH}}_{z_s,v},\qquad B_Z:=\mathrm{CH}_{u,z_1}\otimes_{\mathbb R}\cdots \otimes_{\mathbb R}\mathrm{CH}_{z_s,v}.
\]
We denote the products of the traces and degree maps by \(\operatorname{tr}_Z\) and \(\deg_Z\), respectively. Note that their degree is \(-(d-s)\). Restricting to paths through \(Z\), we get a surjection
\[
r_Z:\widetilde B\to\widetilde B_Z.
\]
In fact, by \eqref{eq:hodge-function}, \(X(a)\) restricts to the sum of the classes of \(a|_{[z_i,z_{i+1}]}\) in the factors. Since a function on one subinterval can be extended constantly on all preceding and following subintervals using its respective endpoint values, and arbitrarily elsewhere, we get the surjectivity. Note that the evaluation maps identify the target with a ring of functions on tuples of paths. 

For a chain \(Z=\{z_1<\cdots<z_s\}\) in \((u,v)\), we define a map
\[
j_Z:\widetilde B_Z\to\widetilde B
\]
by multiplying a lift by \(\prod_{z\in Z}x_z\). The product \(\prod_{z\in Z}x_z\) vanishes on paths missing any vertex of \(Z\), so the definition is independent of the lift. In the geometric setting, this map corresponds to the Gysin map. Note that both maps $r_Z$ and $j_Z$ descend to \(B\) and \(B_Z\). For a chain with one vertex $z$ or two vertices $z<y$, we use the notation \(r_z,j_z,B_z\) or \(r_{zy},j_{zy},B_{zy}\), respectively. Also note that restrictions to nested chains compose naturally. We have the following adjunctions
\begin{equation}\label{eq:hodge-adjunction}
 \operatorname{tr}(f j_Z(y))=\operatorname{tr}_Z(r_Z(f)y),\qquad
 \deg(f j_Z(y))=\deg_Z(r_Z(f)y)
\end{equation}
for \(f\in\widetilde B\) and \(y\in\widetilde B_Z\) in the first identity, and for \(f\in B\) and \(y\in B_Z\) in the second. Actually, the following diagrams commute for fixed $f$.
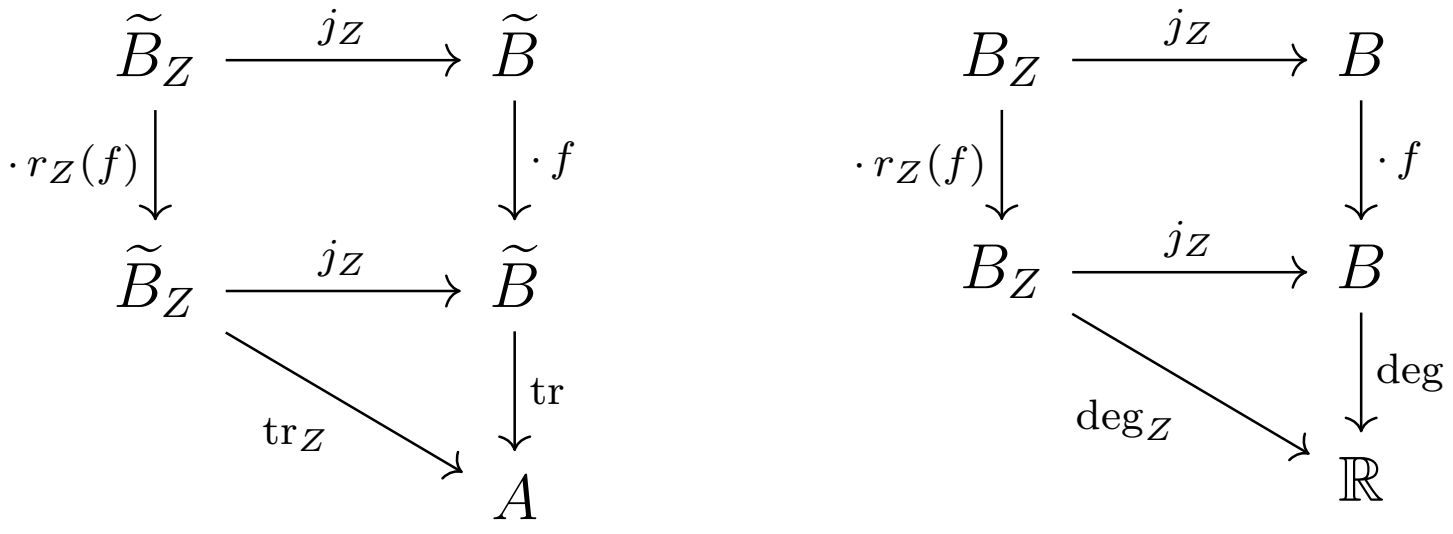
\[
\begin{tikzcd}[column sep=3.8em,row sep=1.8em]
  \widetilde B_Z \arrow[r,"j_Z"] \arrow[d,"{\cdot\,r_Z(f)}"']
    & \widetilde B \arrow[d,"{\cdot\,f}"] \\
  \widetilde B_Z \arrow[r,"j_Z"] \arrow[dr,"{\operatorname{tr}_Z}"']
    & \widetilde B \arrow[d,"{\operatorname{tr}}"] \\
    & A
\end{tikzcd}
\qquad\qquad
\begin{tikzcd}[column sep=3.8em,row sep=1.8em]
  B_Z \arrow[r,"j_Z"] \arrow[d,"{\cdot\,r_Z(f)}"']
    & B \arrow[d,"{\cdot\,f}"] \\
  B_Z \arrow[r,"j_Z"] \arrow[dr,"{\deg_Z}"']
    & B \arrow[d,"{\deg}"] \\
    & \mathbb R
\end{tikzcd}
\]

Indeed, if \(g\in\widetilde B\) lifts \(y\), then \(fg\) lifts \(r_Z(f)y\), giving the projection formula 
\begin{equation}\label{eq:projection}
    f j_Z(y)=j_Z(r_Z(f)y).
\end{equation}
The map \(\operatorname{tr}\circ j_Z\) has degree \(-(d-s)\). By Proposition~\ref{prop:hodge-degree}, exactly one element of the tensor product basis has degree \(d-s\), and the others have lower degree. Hence this map is a scalar multiple of \(\operatorname{tr}_Z\). Take the product of the interior generators of a saturated chain in each subinterval. Applying \(j_Z\) inserts the factors \(x_z\) for \(z\in Z\), and \eqref{eq:degree} gives the same product of \(\lambda(\alpha(e))^{-1}\) over the concatenated chain on both sides. Thus \(\operatorname{tr}\circ j_Z=\operatorname{tr}_Z\). Reduction modulo \(A_+\) gives \(\deg\circ j_Z=\deg_Z\). In particular, the equalities in \eqref{eq:hodge-adjunction} follow.

\subsection{Poincar\'e duality and the signature in the middle degree}
Let \(K:=\operatorname{Frac}(A)\) be the fraction field of $A$. Note that the evaluation map identifies \(\widetilde B\otimes_A K\) with \(K^{\mathcal P_{u,v}}\) over \(K\), since the matrix of the path basis is triangular with nonzero diagonal. In the geometric setting, this is the localization theorem for restriction to the fixed point set \cite[Theorem~3]{Brion98}.

Write \(1_\pi\) for the idempotent of the coordinate \(\pi\in \mathcal{P}_{u,v}\). Choose bases \((f_\pi)\) and \((g_\pi)\) for \(\prec\) and \(\prec^{\rm op}\) according to Proposition~\ref{prop:path-basis}. Note that their supports meet at just one path when the indices are equal. Thus
\begin{equation}\label{eq:Dpi}
    f_\pi g_\pi=D_\pi 1_\pi,\quad \text{ where } D_\pi=\Delta_\pi^\prec\Delta_\pi^{\prec^{\rm op}}=\prod_{e\in\pi}\Delta_e^2\prod_{z\in\pi^\circ}t_{\pi,z},
\end{equation}
where $\pi^\circ$ denotes the interior vertices of the path $\pi$. Note that the degree of the above product is \(k_\prec(\pi)+k_{\prec^{\rm op}}(\pi)=d\). Thus
\[
c_\pi:=D_\pi\operatorname{tr}(1_\pi)=\operatorname{tr}(f_\pi g_\pi)
\]
is a real number independent of \(\prec\) and \(\prec^{\rm op}\), and
\begin{equation}\label{eq:hodge-trace}
 \operatorname{tr}(f)=\sum_{\pi\in\mathcal P_{u,v}}\frac{c_\pi}{D_\pi}\,f(\pi) \quad \text{ for } f \in \widetilde B.
\end{equation}
For an edge \(e:x\to y\), let \(c_e\) denote the real number corresponding to the one-edge path in \([x,y]\). We claim
\begin{equation}\label{eq:hodge-factor}
c_\pi=\prod_{e\in\pi}c_e .
\end{equation}
Indeed, we can prove this by applying the adjunction formula \eqref{eq:hodge-adjunction} over \(K\) with \(Z=\pi^\circ\) to the tensor product of the idempotents of its edges. The image under \(j_Z\) is \((\prod_{z\in\pi^\circ}t_{\pi,z})1_\pi\), while the two traces are \(c_\pi/\prod_e\Delta_e^2\) and \(\prod_e(c_e/\Delta_e^2)\), respectively. 

Now we compute the sign of \(c_e\) in the following lemma.

\begin{lemma}\label{lem:hodge-arrow-sign}
For every edge \(e:a\to b\), we have \((-1)^{\delta(e)}c_e>0\), where $\delta(e)$ is defined in \eqref{eq:SCS}.
\end{lemma}

\begin{proof}
We proceed by induction on \(r_{a,b}:=\ell(b)-\ell(a)\). For a cover \(e\), by formula \eqref{eq:degree}, we have \(c_e=1/\lambda(\alpha(e))>0\). If $e$ is not a cover, by Dyer's formula \eqref{eq:defect}, we can choose a plane \(V\ni\alpha(e)\) with \(m:=\delta_V(e)>0\). Note that the interval \([a,b]_V\) has rank \(2m+1\). We compare \(e\) with a saturated chain in this interval.

Let \(\mathcal P_{a,b}^V\) be the set of paths in \([a,b]_V\), and write \(\eta:=\eta_{V\cap\ker\lambda}\). A path $\pi\in\mathcal P_{a,b}$ belongs to $\mathcal P_{a,b}^V$ precisely when its normalized root labels are all congruent modulo $\eta$. Indeed, if the normalized root labels have a common residue, then applying \eqref{eq:hodge-function} to $h$ and using $h_b>h_a$, we see that this residue is $\overline{\alpha(e)}$ modulo $\eta$. Hence all root labels of $\pi$ lie in $V$.

Fix $\nu\in E^*$ with $\nu(\eta)=1$ and define $q_f$ and $p_\pi$ with respect to $\nu$ as in Section~\ref{subsec:local-reflection-order}. Then for $\pi\in\mathcal P_{a,b}^V$, we have $t_{\pi,z}=\eta p_\pi(z)$. Note that the multiplicity of \(\eta\) in \(D_\pi\) defined in \eqref{eq:Dpi} is 
\[
2\sum_{e'\in\pi}\delta_V(e')+|\pi|-1=2m.
\]
Fix a generic point $\mu\in E^*$ with $\eta(\mu)=0$, and let
\[
H_\pi:=(D_\pi/\eta^{2m})(\mu)\ne0.
\]
For each \(\tau\notin\mathcal P_{a,b}^V\), choose \(z_\tau\) passed through by $\tau$ with \(t_{\tau,z_\tau}(\mu)\ne0\). Then
\[
U:=\prod_{\tau\notin\mathcal P_{a,b}^V}(x_{z_\tau}-t_{\tau,z_\tau})
\]
vanishes at the paths off \(\mathcal P_{a,b}^V\) and has the same nonzero value at \(\mu\) on every path in \(\mathcal P_{a,b}^V\). Adopt the notations from Lemma~\ref{lem:ideal-inclusion-step1}. Let $P\in\mathbb R[X_z\mid z\in(a,b)_V]$ be a homogeneous polynomial with $\deg P=j<2m$. Since $P(t_{\pi,z})=\eta^jP(p_\pi)$ for $\pi\in\mathcal P_{a,b}^V$, multiplying the trace formula \eqref{eq:hodge-trace} for $UP(x_z)$ by $\eta^{2m-j}$ and evaluating at $\mu$, we obtain
\begin{equation}\label{eq:hodge-vanishing}
    \sum_{\pi\in\mathcal P_{a,b}^V}\frac{c_\pi}{H_\pi}P(p_\pi)=0.
\end{equation}
By the definition of $p_\pi$ and the identity $X(h)(\pi)=\xi_b-\xi_a$, we have
\[
\sum_{z\in[a,b]_V}h_zp_\pi(z)=\nu(\xi_b-\xi_a),\qquad \sum_{z\in[a,b]_V}p_\pi(z)=0.
\]
Since $h_a<h_b$, there exist $L_a,L_b\in\mathbb R[X_z\mid z\in(a,b)_V]$ of degree at most one such that $L_a(p_\pi)=p_\pi(a)=X_a(p_\pi)$ and $L_b(p_\pi)=p_\pi(b)=X_b(p_\pi)$ for all $\pi\in\mathcal P_{a,b}^V$. Hence we may replace $X_a$ and $X_b$ by $L_a$ and $L_b$, so that \eqref{eq:hodge-vanishing} holds for all polynomials $P\in\mathbb R[X_z\mid z\in[a,b]_V]$ with $\deg P<2m$. By Lemma~\ref{lem:ideal-inclusion-step1}, this relation is unique up to a scalar. Thus \(c_\pi/H_\pi\) is proportional to \(\lambda_{a,b}^\pi\), with the same scalar for all \(\pi\).

Consider the dihedral framing induced by increasing $q_f$ defined in Section~\ref{subsec:local-reflection-order}. Among the incoming edges at $b$, exactly $m$ edges are larger than $e$. Thus, by \eqref{eq:dihedral-path-weight}, $\lambda_{a,b}^e=1/Q_b'(q_e)$ has sign $(-1)^m$. Let $C$ be the saturated path through all vertices marked $+$. Its labels increase, and each edge is the largest among the incoming edges at its target. Thus all the factors in the formula \eqref{eq:dihedral-path-weight} for \(\lambda_{a,b}^C\) are positive. Also we have \(H_e>0\) and \(H_C>0\), since the edge factors are squares and the \(2m\) interior coordinates \(p_C(z)\) are negative. Comparing the coefficients $c_e/H_e$ and $c_C/H_C$, and using \eqref{eq:hodge-factor} and induction, we get
\[
 \operatorname{sgn}c_e=(-1)^m\operatorname{sgn}c_C =(-1)^{m+\sum_{e'\in C}\delta(e')} =(-1)^{\delta(e)} .\qedhere
\]
\end{proof}

Now we prove the Poincar\'e duality theorem in Theorem~\ref{thm:hodge} (i) and compute the signature in the middle degree.

\begin{proposition}\label{prop:hodge-pairing}
For \(0\le j\leq\lfloor d/2\rfloor\), the bilinear pairing \(B^j\times B^{d-j}\to\mathbb R\) induced by multiplication and the degree map \(\deg\) is non-degenerate. Furthermore, if \(d=2m\), then the signature of 
\[
B^m\times B^m \to\mathbb R, \qquad (x,y)\mapsto\deg(xy)
\]
is given by \(H_{u,v}(-1)\).
\end{proposition}

\begin{proof}
Recall that the matrix \((\operatorname{tr}(f_\pi g_\tau))_{\pi,\tau}\) is upper triangular with respect to the bases \((f_\pi)\) and \((g_\pi)\) for \(\prec\) and \(\prec^{\rm op}\). By definition, its diagonal consists of the nonzero real numbers \(c_\pi\). By \eqref{eq:hodge-factor} and Lemma~\ref{lem:hodge-arrow-sign}, the determinant of \((\operatorname{tr}(f_\pi g_\tau))_{\pi,\tau}\) is a unit of \(A\). After reduction modulo $A_+$ and applying Proposition~\ref{prop:hodge-degree}, we get the stated nondegenerate pairing on \(B\).

Choose \(\nu\in E^*\) such that its values on the normalized positive roots of the parabolic subgroup supported on \(v\) are different. Since a normalized positive combination of two roots lies between their normalizations, we get a reflection order via ordering them by \(\nu(\overline\alpha)\).  We specialize the bilinear form on $\widetilde{B}$ along the segment from \(0\) to \(\nu\). At \(\nu\) every \(D_\pi\) defined in \eqref{eq:Dpi} is nonzero, and the idempotents diagonalize the pairing. Since \(\nu(t_{\pi,z})\) is negative exactly at an ascent with respect to the reflection order given by \(\nu(\overline\alpha)\), Lemma~\ref{lem:hodge-arrow-sign} and \eqref{eq:hodge-factor} give the sign at \(\pi\) as
\[
(-1)^{\sum_{e\in\pi}\delta(e)+\operatorname{asc}_\prec(\pi)}=(-1)^{d-k_\prec(\pi)},
\]
where the equality follows from
\[
\begin{aligned}
d-k_\prec(\pi)&=\ell(v)-\ell(u)-1-\frac{\ell(v)-\ell(u)-|\pi|}{2}-\operatorname{des}_\prec(\pi)\\
&=\frac{\ell(v)-\ell(u)-|\pi|}{2}+|\pi|-1-\operatorname{des}_\prec(\pi)\\
&=\sum_{e\in\pi}\delta(e)+\operatorname{asc}_\prec(\pi).
\end{aligned}
\]

For even \(d\), summing over paths $\pi \in \mathcal{P}_{u,v}$ gives \(H_{u,v}(-1)\) by the path formula~\eqref{eq:fmv-path-sum}. At $0$, each pair of distinct complementary degrees is hyperbolic by Poincar\'e duality and hence contributes zero to the signature. Since the signature is constant along the segment from \(0\) to \(\nu\), this proves the assertion on the signature.
\end{proof}

\subsection{Hard Lefschetz theorem and Hodge--Riemann relations}
For chains with a single vertex $z$, we need the following lemma about simultaneous restriction to the rings \(B_z\). For a class $w_z$ in \(B_z\), we write \(w_z|_{zy}\) for its image in \(B_{zy}\).

\begin{lemma}\label{lem:hodge-lift}
Suppose \(2j+1<d\). If \(w_z\in B_z^j\) satisfy \(w_z|_{zy}=w_y|_{zy}\) for all $y$ with \(u<z<y<v\), then there is a class \(b\in B^j\) with \(r_z(b)=w_z\) for every \(z\).
\end{lemma}

\begin{proof}
In degree $j$, consider the cochain complex
\[
0\longrightarrow B^j\xrightarrow{d^0}\bigoplus_{|Z|=1}B_Z^j\xrightarrow{d^1}\bigoplus_{|Z|=2}B_Z^j\xrightarrow{d^2}\cdots,
\]
where for $w=(w_Z)_{|Z|=s}$ and $Z'=\{z_1<\cdots<z_{s+1}\}$, the differential $d^s$ is given by 
\[
(d^s w)_{Z'}:=\sum_{i=1}^{s+1}(-1)^{i-1}w_{Z'\setminus\{z_i\}}|_{Z'}.
\]
Here we use the convention $B_\varnothing:=B$. To prove the lemma, it suffices to show that this complex is exact in position one.

Fix a reflection order and first work over $A$. We filter each $\widetilde B_Z$ by vanishing on the paths preceding $\pi$ in the corresponding lexicographic order. Note that the products of the path basis elements on the subintervals are triangular with respect to the same order, so each step of the filtration is spanned by a subset of an $A$-basis. Hence the filtration descends to the reduction modulo $A_+$ and is preserved by the restriction maps. For a path $\pi$ with $m$ edges and descent set $D$, the successive quotient corresponding to $\pi$ has a one-dimensional summand for each subchain $Z\subseteq\pi^\circ$, in degree
\[
j=(\ell(v)-\ell(u)-m)/2+|D\setminus Z|.
\]
When we insert a vertex $z$ into $Z$, the ratio of the two leading coordinates in \eqref{eq:path-diagonal} is $1$ if $z$ is an ascent and $t_{\pi,z}$ if $z$ is a descent. In particular, the latter ratio vanishes upon reduction modulo $A_+$. If $\pi$ has an ascent, then for each fixed subset of descents in $Z$, the resulting complex is the augmented cochain complex of the simplex on the ascents, up to a degree shift and changes of signs of the basis vectors. Hence the successive quotient is exact. If $\pi$ has only descents, then a one-dimensional summand in position $s=|Z|$ satisfies
\[
s+2j=d+(m-1-s)\geq d.
\]
Thus every successive quotient is exact in position one whenever $1+2j<d$. Since the filtration is finite, the original complex is also exact in position one. This proves the lemma.
\end{proof}

\begin{proof}[Proof of Theorem~\ref{thm:hodge}]
By Propositions~\ref{prop:hodge-degree} and~\ref{prop:hodge-pairing}, it remains to prove the hard Lefschetz theorem (HL) and the Hodge--Riemann relations (HR). We follow the classical inductive approach to do induction on \(\ell(v)-\ell(u)\), which is denoted by \(d+1\). If \(u\lessdot v\), then \(d=0\), \(B=\mathbb R\), and HL and HR hold trivially. For \(d=1\), by \eqref{eq:degree} and the observation that $a_z>0$ for $u<z<v$ in an ample class $L=\sum_{u<z<v}a_z x_z$, we have 
\[
\deg(L)=\sum_{u<z<v}a_z\deg(x_z)>0.
\]
Thus \(L:B^0\to B^1\) is an isomorphism between one-dimensional spaces, and the form \((a,b)\mapsto\deg(Lab)\) is positive definite on \(B^0\).

Suppose \(d>1\) and let \(L=\sum_{u<z<v}a_z x_z\) be an ample class satisfying \eqref{eq:ample}. For a nonempty chain \(Z\), we claim that the restriction \(L_Z:=r_Z(L)\) is a sum of ample classes on the successive subintervals. Indeed, on each subinterval, we may subtract from \(a\) the affine function of \(h\) with the same endpoint values. This preserves the conditions in \eqref{eq:ample} and, by \eqref{eq:hodge-function}, gives the same class in the ordinary Chow ring. Thus by induction and \cite[Proposition~7.7]{AHK18}, HL and HR hold for \(L_Z\) on \(B_Z\).

To get HL and HR for \(L\) on \(B\), we use a substitute for the weak Lefschetz theorem in the classical inductive approach to establish HL and HR (see \cite[Section~2.4]{Williamson16}). Our use of the restriction maps is analogous to the use of
the Rouquier complex in \cite{EW14}. The claim is that the restrictions \(r_z\) are jointly injective for $u<z<v$ in degrees below \(d\). Indeed, if \(w\in B^j\) restricts to zero for every \(z\), then by the projection formula~\eqref{eq:projection},
\(x_z w=j_z(r_z(w))=0\) for every \(z\). Since the \(x_z\) generate \(B\), \(w\) pairs to zero with \(B^{d-j}\) for \(j<d\). By Poincar\'e duality, we have \(w=0\).

For HL, we use a similar argument as in \cite[Proposition~7.15]{AHK18}. Let \(k:=d-2j\). Suppose \(k>0\) and \(L^k w=0\) for \(w\in B^j\). Then \(r_z(w)\) is primitive in \(B_z^j\) for $L_z$, and the second adjunction in \eqref{eq:hodge-adjunction} gives
\[
 0=(-1)^j\deg(w^2L^k) =\sum_z a_z(-1)^j\deg_z\bigl(r_z(w)^2L_z^{k-1}\bigr).
\]
Now, HR for $L_z$ on \(B_z\) forces \(r_z(w)=0\) for every \(z\), hence \(w=0\). Thus \(L^k\) is an injection and hence an isomorphism by Poincar\'e duality. For \(k=0\), it is the identity map which satisfies HL trivially. Also,
\[
\deg(L^d)=\sum_z a_z\deg_z(L_z^{d-1})>0
\]
by HR for $L_z$ on $B_z$ in degree zero, which proves HR for $L$ on $B$ in degree zero. 

For \(0\le i\le d/2\), write 
\[
P^i:=\ker(L^{d-2i+1}\colon B^i\to B^{d-i+1})
\]
for the primitive subspace of $B^i$ with respect to $L$. Suppose \(0<j<d/2\) and let \(x\in P^j\). By the Lefschetz decomposition in \(B_z\), we have a unique expression 
\[
r_z(x)=p_z+L_z w_z
\]
with \(L_z^k p_z=0\) and \(w_z\in B_z^{j-1}\). Set 
\[
x':=x-\sum_z a_z j_z(w_z).
\]
By the above decomposition, we have $L_z^{k+1}w_z=L_z^k r_z(x)=r_z(L^kx)$. By the projection formula~\eqref{eq:projection}, we have
\[
 \begin{aligned}
 L^{k+1}x'
   &= L^{k+1}x-\sum_z a_zj_z(L_z^{k+1}w_z)\\
   &= L^{k+1}x-\sum_z a_zj_z(r_z(L^kx))\\
   &= L^{k+1}x-\Big(\sum_z a_zx_z\Big)L^kx=0 .
 \end{aligned}
\]
Thus \(x'\in P^j\) and the assignment \(x\mapsto x'\) is a linear endomorphism of \(P^j\). For \(z<y\), let
\[
\delta_{zy}:=w_z|_{zy}-w_y|_{zy}.
\]
The two expressions for \(r_{zy}(x)\) give
\[
L_{zy}\delta_{zy}=p_y|_{zy}-p_z|_{zy},
\]
so
\(L_{zy}^{k+1}\delta_{zy}=0\) and hence $\delta_{zy}$ is a primitive class in $B_{zy}$ with respect to $L_{zy}$.

For any $z\in (u,v)$, choose \(\widetilde w_z\in B^{j-1}\) which is a lift of \(w_z\). Since 
\[
x_z x_y=0
\]
for incomparable vertices $z$ and $y$, expanding 
\[
\sum_z a_z x_z(x-L\widetilde w_z)^2-L(x')^2
\]
gives 
\[
L\sum_{z<y}a_z a_y x_z x_y(\widetilde w_z-\widetilde w_y)^2.
\]
After multiplication by \(L^{k-1}\),  by the adjunction formula \eqref{eq:hodge-adjunction}, we get
\begin{equation}\label{eq:computeHR}
(-1)^j\deg\bigl((x')^2L^k\bigr)=\sum_z a_z(-1)^j\deg_z\bigl(p_z^2L_z^{k-1}\bigr)+\sum_{z<y}a_z a_y(-1)^{j-1}\deg_{zy}\bigl(\delta_{zy}^2L_{zy}^k\bigr).
\end{equation}
Note that both sums are nonnegative by HR on \(B_z\) and \(B_{zy}\). If the LHS is zero, all \(p_z\) and \(\delta_{zy}\) vanish. By Lemma~\ref{lem:hodge-lift}, there is \(b\in B^{j-1}\) with \(r_z(b)=w_z\) for every \(z\). Then, by joint injectivity, we have \(x=Lb\). Hence 
\[
L^{k+2}b=L^{k+1}x=0.
\]
By HL on $B$ in degree $j-1$, we get \(b=0\). Thus the linear endomorphism \(x\mapsto x'\) is injective, hence surjective. By the identity \eqref{eq:computeHR}, we get HR for $L$ on \(P^j\).

Finally we prove the crucial case of HR for the middle degree to close the induction. Suppose \(d=2m>0\). Each Lefschetz string starting in degree \(i\) contributes \(q^i(1+\cdots+q^{2m-2i})\) to the Hilbert series. By Theorem~\ref{thm:hilbert} and Proposition~\ref{prop:hodge-pairing}, the signature on \(B^m\) is therefore \(H_{u,v}(-1)=\sum_{i=0}^m(-1)^i\dim P^i\). In the orthogonal decomposition \(B^m=\bigoplus_{i=0}^m L^{m-i}P^i\), each summand with \(i<m\) has sign \((-1)^i\) by the preceding argument. Hence the signature on \(P^m\) is \((-1)^m\dim P^m\), proving HR in the critical degree. This closes the induction proof of the hard Lefschetz theorem and the Hodge--Riemann bilinear relations.
\end{proof}

\bibliographystyle{plain}
\bibliography{ref}
\end{document}